\documentclass[11pt, a4paper]{article}
\usepackage[a4paper, margin=2.5cm]{geometry}
\usepackage[utf8]{inputenc}
\usepackage[T1]{fontenc}
\usepackage[english]{babel}
\usepackage{lmodern}
\usepackage{amsmath, amssymb, amsthm, booktabs}
\usepackage{esint}
\usepackage{hyperref}

\newtheorem{theorem}{Theorem}[section]
\newtheorem{lemma}[theorem]{Lemma}
\newtheorem{proposition}[theorem]{Proposition}
\newtheorem{corollary}[theorem]{Corollary}
\theoremstyle{definition}
\newtheorem{definition}[theorem]{Definition}
\theoremstyle{remark}
\newtheorem{remark}[theorem]{Remark}

\numberwithin{equation}{section}

\title{Singular Bending-Compliance Limits of Immersed Elastic Shells in Stokes Flow: Trace Invariance, $\Gamma$-Convergence, Coupled Mellin Analysis, and Nonlinear Evolutionary Convergence}
\author{Pilhwa Lee\\
Department of Mathematics, Morgan State University\\
Baltimore, MD 21251, USA\\
\texttt{Pilhwa.Lee@morgan.edu}}
\date{December 30, 2026}

\begin{document}
\maketitle

\begin{abstract}
We develop the complete functional analytic, variational, spectral, and evolutionary theory for immersed elastic membranes and thin shells with concentrating bending compliance in low-Reynolds-number creeping Stokes flow ($\mathrm{Re}=0$) in bounded smooth domains $\Omega \subset \mathbb{R}^{d}$ ($d \in \{2,3\}$). Centered on the Peskin trace-spreading duality operator $G_{0}(X) = S_{X}^{*}K_{\mathrm{Stokes}}S_{X} \in \mathcal{B}(L^{2}(\Sigma)^{d}, L^{2}(\Sigma)^{d})$ on closed codimension-$1$ hypersurfaces $\Sigma$, our unified analysis proceeds in two parts.

First, on the static and linearized-evolutionary side, we establish: (i) curvature-independent Sobolev trace and single-layer regularity bounds under uniform boundary clearance and a uniform chord-arc (bi-Lipschitz) condition, together with the exact spectral characterization of $G_{0}$ (including its one-dimensional pressure nullspace $\ker(G_{0}) = \operatorname{span}\{n\}$ and strict positive-definiteness on $(\operatorname{span}\{n\})^{\perp}$); (ii) full De Giorgi $\Gamma$-convergence of localized compliance-weighted elastic energy functionals $\mathcal{E}_{\epsilon} \to \mathcal{E}_{0}$ in $L^{2}(\mathbb{S}^{1})^{2}$, where optimal $\operatorname{sech}$-type inner curvature layers collapse weakly-* in Radon measures to isolated Dirac hinges with finite quadratic stiffness $K_{j} = c_{j}^{-1}$, with a rigorous closure recovery sequence across non-parallel panels and explicit exclusion of foldback cusps; (iii) uniform operator-norm convergence $\|G_{0}(X_{\epsilon}) - G_{0}(X_{0})\|_{\mathcal{B}(L^{2},L^{2})} \le C\|X_{\epsilon} - X_{0}\|_{C^{0}(\mathbb{S}^{1})}^{\alpha}$ ($\alpha \in (0,1/2)$) despite $\mathcal{O}(\epsilon^{-1})$ curvature blowup; (iv) 3D codimension-$1$ surface trace invariance contrasted with the sharp $\frac{1}{4\pi\mu}\ln(1/\epsilon)$ divergence threshold for codimension-$2$ filaments; and (v) an unconditional global-in-time evolutionary limit for the linearized convex Stokes--Peskin gradient flow via Mosco convergence in $\mathcal{H} = \operatorname{Dom}(G_{\Sigma_{0}}^{-1/2})$.

Second, for the full nonlinear cornered Stokes--Peskin free-boundary PDE $\dot{X} = G_{0}(X)F(X,\lambda)$ coupled to the inextensibility constraint $\partial_{s}\dot{X} \cdot \tau = 0$ on piecewise-regular closed curves $X : \mathbb{S}^{1} \to \Omega$ with isolated corners $S = \{s_{1},\dots,s_{k}\}$ and interior opening angles $\omega_{j} = \pi - |\Delta\theta_{j}| \in (0,\pi)$, we introduce inhomogeneous corner-weighted Kondratiev spaces $\tilde{K}_{\beta}^{m}(\mathbb{S}^{1}\setminus S)$ obtained by adjoining finite-dimensional one-sided Taylor jets at $S$ to weighted remainders. Within this framework, we: (vi) derive the exact finite-dissipation corner transmission conditions and algebraic one-sided tension traces; (vii) prove inf-sup coercivity and invertibility of the nonlocal tension operator $-\mathcal{L}_{X} : \mathcal{T}_{S,0} \to \mathcal{T}_{S,0}^{*}$; (viii) freeze $G_{0}(X)$ at each corner tangent cone $\Gamma_{j}$ to compute the explicit $4 \times 4$ coupled Mellin symbol pencil $\mathfrak{A}_{\omega_{j}}(z)$, establish analytic exclusion of complex roots in the critical strip and Fredholm index $0$, and prove local Lipschitz continuity of $X \mapsto G_{0}(X)$ under varying opening angles; (ix) establish uniform sectorial resolvent estimates, causal parabolic trace lifting, maximal $L^{2}$-regularity, and local well-posedness on $[0,T_{0}]$ via a Banach fixed-point argument; and (x) prove conditional evolutionary $\epsilon \to 0^{+}$ convergence (via weak-strong uniqueness) of uniformly admissible energy-dissipative regularized solutions to the limiting cornered flow (under higher-regularity compatible initial data ensuring bounded tension) using coercivity of the modulated relative energy and a corner-compatible Piola-transformed ALE diffeomorphism, and upgrade this result to unconditional short-time convergence for energy-dissipative weak solutions under an explicit sub-foldback initial energy bound $\max_{j}\sqrt{2c_{j}\mathcal{E}_{0}[X^{(0)}]} < \pi$. Appendix~\ref{app:lubrication} records corrected 2D hinge lubrication asymptotics and a Rayleigh-quotient ill-conditioning bound in bounded domains.
\end{abstract}


\section{Introduction and Unified Formulation}

Let $\Omega \subset \mathbb{R}^{d}$ ($d \in \{2,3\}$) be an open, bounded, simply connected fluid domain with smooth boundary $\partial\Omega \in C^{\infty}$, and let $\Sigma \subset \Omega$ be an orientable, compact, closed, embedded elastic membrane or shell of codimension $1$ parameterized by an immersion $X : \mathcal{M} \to \Omega$ ($\mathcal{M} = \mathbb{S}^{1}$ for $d=2$, or a closed 2D manifold for $d=3$). In creeping Stokes flow ($\mathrm{Re}=0$), the velocity $u : \Omega \to \mathbb{R}^{d}$ and pressure $p : \Omega \to \mathbb{R}$ satisfy
\begin{equation}\label{eq:stokes}
\begin{cases}
-\mu\Delta u + \nabla p = S_{X}F & \text{in } \Omega, \\
\nabla \cdot u = 0 & \text{in } \Omega, \\
u = 0 & \text{on } \partial\Omega,
\end{cases}
\end{equation}
where $\mu > 0$ is the dynamic viscosity, $F(s) = -\frac{\delta\mathcal{E}}{\delta X}(s)$ is the Lagrangian elastic force density, and the Peskin spreading and trace-interpolation operators~\cite{Peskin2002,Lee2007,LeeGriffithPeskin2010} are
\begin{equation}\label{eq:peskin-ops}
(S_{X}F)(x) := \int_{\mathcal{M}} F(s)\,\delta(x - X(s))\,ds,
\qquad
\dot{X}(s) = (S_{X}^{*}u)(s) := \int_{\Omega} u(x)\,\delta(x - X(s))\,dx = u(X(s)).
\end{equation}
Foundational local well-posedness results for the 2D and 3D Peskin problems were established by Mori, Rodenberg, and Spirn~\cite{MoriRodenbergSpirn2019} and Chen and Nguyen~\cite{ChenNguyen2023} in critical Sobolev and H\"older spaces for smooth or slightly rough immersed interfaces, while convergence of modified immersed boundary discretizations was studied in~\cite{MoriOlmstedPeskin2008}. On the variational side, De Giorgi $\Gamma$-convergence of dry elastic plates and shells is classical~\cite{FrieseckeJamesMuller2002,Ciarlet1998}. 

A primary biophysical motivation for this singular regime is the wrinkling and
localized creasing of the nuclear envelope during cellular migration through
confined microenvironments~\cite{Lomakin2020, Venturini2020}. As a cell squeezes through narrow pores or
microchannels at low Reynolds number, mechanical compression and local softening
or remodeling of the nuclear lamina drive the envelope to develop sharp,
high-curvature folds separating comparatively smooth panels. Modeling such
extreme nuclear deformations in creeping intracellular and cytoskeletal Stokes
flow requires capturing both the collapsing bending-layer geometry and the
resulting cornered free-boundary dynamics without losing uniform control of the
fluid--structure coupling operator.

When bending compliance concentrates into narrow crease zones of width $\mathcal{O}(\epsilon)$, the curvature $\kappa_{\epsilon}$ blows up as $\mathcal{O}(\epsilon^{-1})$ while the limiting interface $X_{0}$ retains only bi-Lipschitz ($C^{0,1}$) regularity with isolated corners $S := \{s_{1},\dots,s_{k}\} \subset \mathbb{S}^{1}$ (with $\mathbb{S}^{1} \cong \mathbb{R}/L\mathbb{Z}$ and cyclic indexing $s_{k+1} = s_{1}$), dividing $\mathbb{S}^{1}\setminus S$ into open panels $I_{j} := (s_{j}, s_{j+1})$, $j = 1,\dots,k$. Denoting the unit tangent $\tau = \partial_{s}X = (\cos\theta, \sin\theta)$, inward unit normal $n = (-\sin\theta, \cos\theta)$, and curvature $\kappa = \partial_{s}\theta$ on $\mathbb{S}^{1}\setminus S$, the crease jump angles and interior opening angles are
\begin{equation}\label{eq:angles}
\Delta\theta_{j} := \theta(s_{j}^{+}) - \theta(s_{j}^{-}) \in (-\pi,\pi)\setminus\{0\},
\qquad
\omega_{j} := \pi - |\Delta\theta_{j}| \in (0,\pi).
\end{equation}
In the singular limit, the articulated shell energy is
\begin{equation}\label{eq:E0-intro}
\mathcal{E}_{0}[X] := \frac{b_{0}}{2}\int_{\mathbb{S}^{1}\setminus S} |\kappa_{X}(s)|^{2}\,ds + \sum_{j=1}^{k} \frac{K_{j}}{2}|\Delta\theta_{j}|^{2} + P(V(X) - V_{0}),
\end{equation}
and the limiting nonlinear cornered Stokes--Peskin free-boundary PDE reads
\begin{equation}\label{eq:cornered-pde}
\begin{cases}
\dot{X} = G_{0}(X)F(X,\lambda), \\
\partial_{s}\dot{X} \cdot \tau = 0
\end{cases}
\quad \text{on } \mathbb{S}^{1}\setminus S,
\qquad
F(X,\lambda) = -b_{0}\partial_{s}\bigl((\partial_{s}\kappa)n\bigr) + \partial_{s}(\lambda\tau),
\end{equation}
where $G_{0}(X) := S_{X}^{*}K_{\mathrm{Stokes}}S_{X}$ (note that the constant pressure force $Pn$ arising from $\delta\mathcal{E}_{0}$ in Proposition~\ref{prop:corner-bc} lies in $\ker(G_{0}) = \operatorname{span}\{n\}$ by Theorem~\ref{thm:spectral-G0} and therefore drops out of \eqref{eq:cornered-pde}), subject to continuity $X(s_{j}^{+}) = X(s_{j}^{-})$ and the nonlinear corner transmission conditions derived in Section~\ref{sec:corner-bc}.

\subsection*{Organization of the Paper}
\begin{itemize}
\item Section~\ref{sec:functional} establishes curvature-independent single-layer regularity, trace invariance, and the exact spectral structure and nullspace $\ker(G_{0}) = \operatorname{span}\{n\}$ of $G_{0}$.
\item Section~\ref{sec:gamma} proves optimal $\operatorname{sech}$-layer concentration, full De Giorgi $\Gamma$-convergence $\mathcal{E}_{\epsilon} \to \mathcal{E}_{0}$ in $L^{2}(\mathbb{S}^{1})^{2}$, and uniform operator-norm convergence $\|G_{0}(X_{\epsilon}) - G_{0}(X_{0})\|_{\mathcal{B}(L^{2},L^{2})} \le C\|X_{\epsilon} - X_{0}\|_{C^{0}}^{\alpha}$.
\item Section~\ref{sec:3d} extends trace invariance to 3D closed surfaces and proves the sharp $\frac{1}{4\pi\mu}\ln(1/\epsilon)$ divergence threshold for codimension-$2$ filaments.
\item Section~\ref{sec:linearized} proves an unconditional global-in-time evolutionary limit for the linearized convex Stokes--Peskin gradient flow via Mosco convergence in $\mathcal{H} = \operatorname{Dom}(G_{\Sigma_{0}}^{-1/2})$.
\item Section~\ref{sec:corner-bc} derives the finite-dissipation corner transmission conditions and proves inf-sup coercivity and invertibility of the nonlocal tension operator $-\mathcal{L}_{X}$.
\item Section~\ref{sec:kondratiev} introduces the inhomogeneous corner-weighted Kondratiev spaces $\tilde{K}_{\beta}^{m}(\mathbb{S}^{1}\setminus S)$ that retain nonzero corner velocities, arc-length parameterizations, hinge moments, and tension traces.
\item Section~\ref{sec:mellin} performs tangent-cone freezing to compute the explicit $4 \times 4$ coupled Mellin symbol pencil $\mathfrak{A}_{\omega_{j}}(z)$, excludes complex roots in the critical strip, establishes Fredholm index $0$ and local Lipschitz continuity of $X \mapsto G_{0}(X)$, and proves uniform sectorial resolvent estimates, causal parabolic trace lifting, maximal $L^{2}$-regularity, local well-posedness on $[0,T_{0}]$, and higher time regularity ensuring bounded tension.
\item Section~\ref{sec:nonlinear-conv} proves conditional evolutionary $\epsilon \to 0^{+}$ convergence (via weak-strong uniqueness) of uniformly admissible energy-dissipative regularized solutions to the limiting cornered flow via coercivity of the modulated relative energy and a corner-compatible Piola-transformed ALE diffeomorphism, together with uniform short-time admissibility and unconditional short-time convergence for weak solutions under a sub-foldback energy bound.
\item Appendix~\ref{app:lubrication} records the corrected 2D hinge lubrication asymptotics and the Rayleigh-quotient ill-conditioning bound.
\end{itemize}

\section{Functional Analytic Machinery and Peskin Duality}\label{sec:functional}

Let $L_{\sigma}^{2}(\Omega)^{d} = \{u \in L^{2}(\Omega)^{d} : \nabla \cdot u = 0,\, u \cdot n|_{\partial\Omega} = 0\}$ and $V := H_{0,\sigma}^{1}(\Omega)^{d} = H_{0}^{1}(\Omega)^{d} \cap L_{\sigma}^{2}(\Omega)^{d}$. The weak formulation of \eqref{eq:stokes} for $f \in V^{*}$ seeks $u \in V$ such that
\begin{equation}\label{eq:stokes-weak}
a(u,v) := 2\mu \int_{\Omega} e(u) : e(v)\,dx = \langle f, v \rangle_{V^{*}, V} \qquad \forall v \in V,
\end{equation}
where $e(u) = \frac{1}{2}(\nabla u + (\nabla u)^{T})$. By Korn's and Poincar\'e's inequalities and the Lax--Milgram theorem~\cite{Brezis2011,Evans2010}, $a(u,u) \ge \mu C_{K}\|u\|_{H^{1}(\Omega)^{d}}^{2}$, yielding a unique isometric isomorphism $K_{\mathrm{Stokes}} : V^{*} \to V$ (with respect to $a(\cdot,\cdot)$) satisfying $\|K_{\mathrm{Stokes}}\|_{\mathcal{B}(H^{-1}, H^{1})} \le (\mu C_{K})^{-1}$.

To ensure uniform flattening radii independent of curvature and pinching, we say a closed embedded $\Sigma \subset \Omega$ of codimension $1$ (with parameterization $X : \mathcal{M} \to \Omega$) belongs to $\mathcal{G}(\delta_{0}, L_{1}, c_{*})$ if
\begin{equation}\label{eq:geom-class}
\operatorname{dist}(\Sigma, \partial\Omega) \ge \delta_{0} > 0,
\qquad
c_{*} d_{\mathcal{M}}(s, s') \le |X(s) - X(s')| \le L_{1} d_{\mathcal{M}}(s, s') \quad \forall s, s' \in \mathcal{M},
\end{equation}
where $d_{\mathcal{M}}$ is the geodesic distance on $\mathcal{M}$.

\begin{lemma}[Curvature-Independent Single-Layer Regularity and Trace Bounds]\label{lem:single-layer}
Let $\Omega \subset \mathbb{R}^{d}$ ($d \in \{2,3\}$) be a bounded smooth domain, and let $\Sigma \in \mathcal{G}(\delta_{0}, L_{1}, c_{*})$ be a closed codimension-$1$ hypersurface. For any $F \in L^{2}(\Sigma)^{d}$ and any $\delta \in (0,1/2)$, the Eulerian distribution $f = SF$ belongs to $H^{-1/2-\delta}(\Omega)^{d}$ with
\begin{equation}\label{eq:SF-bound}
\|SF\|_{H^{-1/2-\delta}(\Omega)^{d}} \le C_{\delta}\|F\|_{L^{2}(\Sigma)^{d}},
\end{equation}
and the corresponding Stokes velocity field $u = K_{\mathrm{Stokes}}(SF)$ satisfies
\begin{equation}\label{eq:u-bound}
\|u\|_{H^{3/2-\delta}(\Omega)^{d}} \le C_{\delta}'\|F\|_{L^{2}(\Sigma)^{d}}.
\end{equation}
Consequently, the trace $S^{*}u = u|_{\Sigma}$ is well-defined and bounded into $H^{1-\delta}(\Sigma)^{d}$:
\begin{equation}\label{eq:trace-bound}
\|S^{*}u\|_{H^{1-\delta}(\Sigma)^{d}} \le C_{\delta}''\|F\|_{L^{2}(\Sigma)^{d}},
\end{equation}
where $C_{\delta}, C_{\delta}', C_{\delta}''$ depend only on $\Omega, \mu, \delta, \delta_{0}, L_{1}, c_{*}$ and are independent of second derivatives (curvature) of $\Sigma$. In particular, $H^{1-\delta}(\Sigma)^{d} \hookrightarrow\hookrightarrow L^{2}(\Sigma)^{d}$ compactly for both $d=2$ and $d=3$. Moreover, in dimension $d=2$, $u$ embeds continuously into $C^{0,1/2-\delta}(\overline{\Omega})^{2}$.
\end{lemma}

\begin{proof}
For any $v \in H^{1/2+\delta}(\Omega)^{d}$ ($\delta \in (0,1/2)$), the uniform clearance $\operatorname{dist}(\Sigma,\partial\Omega) \ge \delta_{0}$ and the uniform chord-arc condition \eqref{eq:geom-class} yield a finite covering of $\Sigma$ by balls of uniform radius $r_{0} = r_{0}(\delta_{0}, L_{1}, c_{*})$ in which $\Sigma$ is locally a Lipschitz graph with uniform Lipschitz constant depending only on $L_{1}/c_{*}$. By the standard Lipschitz-domain Sobolev trace theorem~\cite{Leoni2017} applied in each chart and summed over the finite covering,
\[
\|S^{*}v\|_{L^{2}(\Sigma)^{d}} \le C_{\delta}\|v\|_{H^{1/2+\delta}(\Omega)^{d}},
\]
with $C_{\delta}$ strictly independent of the curvature of $\Sigma$. By duality,
\[
|\langle SF, v \rangle| = \left|\int_{\Sigma} F \cdot S^{*}v\,ds\right| \le \|F\|_{L^{2}(\Sigma)^{d}}\|S^{*}v\|_{L^{2}(\Sigma)^{d}} \le C_{\delta}\|F\|_{L^{2}(\Sigma)^{d}}\|v\|_{H^{1/2+\delta}(\Omega)^{d}},
\]
which establishes \eqref{eq:SF-bound} by the density of smooth vector fields in $H^{1/2+\delta}(\Omega)^{d}$. Since $\partial\Omega \in C^{\infty}$, standard elliptic regularity for the Dirichlet Stokes system \eqref{eq:stokes} gives $K_{\mathrm{Stokes}} : H^{-1/2-\delta}(\Omega)^{d} \to H^{3/2-\delta}(\Omega)^{d} \cap V$ with operator norm depending only on $\Omega, \mu$, and $\delta$. Applying this bound to $f = SF$ yields \eqref{eq:u-bound}. A second application of the uniform Lipschitz-domain trace theorem in the same covering of $\Sigma$ then maps $H^{3/2-\delta}(\Omega)^{d}$ continuously into $H^{1-\delta}(\Sigma)^{d}$, proving \eqref{eq:trace-bound} with constants strictly independent of the curvature of $\Sigma$. Compactness of $H^{1-\delta}(\Sigma)^{d} \hookrightarrow\hookrightarrow L^{2}(\Sigma)^{d}$ follows from the Rellich--Kondrachov theorem, and in dimension $d=2$ the Sobolev embedding $H^{3/2-\delta}(\Omega)^{2} \hookrightarrow C^{0,1/2-\delta}(\overline{\Omega})^{2}$ gives the stated H\"older continuity of $u$.
\end{proof}

\begin{theorem}[Spectral Structure and Exact Nullspace of $G_{0}$]\label{thm:spectral-G0}
Let $\Sigma \in \mathcal{G}(\delta_{0}, L_{1}, c_{*})$ be a closed, orientable, connected codimension-$1$ hypersurface with a.e.\ defined unit outward normal $n \in L^{\infty}(\Sigma)^{d}$ separating $\Omega$ into a bounded interior domain $\Omega_{\mathrm{int}}$ and an exterior domain $\Omega_{\mathrm{ext}} = \Omega \setminus \overline{\Omega_{\mathrm{int}}}$. The composite operator $G_{0} := S^{*}K_{\mathrm{Stokes}}S : L^{2}(\Sigma)^{d} \to L^{2}(\Sigma)^{d}$ is linear, bounded, self-adjoint, compact, and positive semidefinite. Moreover:
\begin{enumerate}
\item Its exact nullspace is the one-dimensional pressure-jump mode:
\begin{equation}\label{eq:ker-G0}
\ker(G_{0}) = \operatorname{span}\{n\}.
\end{equation}
\item Restricted to the closed orthogonal complement $L_{n,\perp}^{2}(\Sigma)^{d} := \{F \in L^{2}(\Sigma)^{d} : \int_{\Sigma} F \cdot n\,ds = 0\} = (\operatorname{span}\{n\})^{\perp}$, $G_{0}$ is strictly positive-definite and maps $L_{n,\perp}^{2}(\Sigma)^{d}$ into itself.
\end{enumerate}
\end{theorem}

\begin{proof}
Linearity, boundedness, and compactness follow directly from Lemma~\ref{lem:single-layer}. For any $F_{1}, F_{2} \in L^{2}(\Sigma)^{d}$, letting $u_{i} = K_{\mathrm{Stokes}}(SF_{i}) \in V$, we have
\[
(G_{0}F_{1}, F_{2})_{L^{2}(\Sigma)^{d}} = \langle SF_{2}, u_{1} \rangle_{V^{*},V} = a(u_{2}, u_{1}) = 2\mu \int_{\Omega} e(u_{1}) : e(u_{2})\,dx,
\]
which is symmetric and nonnegative, proving self-adjointness and positive semidefiniteness.

To prove (1), observe that $F \in \ker(G_{0})$ if and only if $a(u,u) = 0$ where $u = K_{\mathrm{Stokes}}(SF) \in V$. By Korn's and Poincar\'e's inequalities, $a(u,u) = 0$ if and only if $u \equiv 0$ in $\Omega$, which by \eqref{eq:stokes-weak} is equivalent to $SF = 0$ in $V^{*}$, i.e., $\int_{\Sigma} F \cdot v\,ds = 0$ for all $v \in V$. By the divergence theorem, for any $c \in \mathbb{R}$ and any $v \in V$,
\[
\int_{\Sigma} (cn) \cdot v\,ds = c\int_{\Omega_{\mathrm{int}}} \nabla \cdot v\,dx = 0,
\]
so $\operatorname{span}\{n\} \subseteq \ker(G_{0})$. Conversely, suppose $F \in \ker(G_{0})$, so that $SF = 0$ in $V^{*}$. By de Rham's theorem for the Stokes operator, there exists a distribution $p \in L_{0}^{2}(\Omega)$ such that $\nabla p = SF$ in $\mathcal{D}'(\Omega)^{d}$. Since $\operatorname{supp}(SF) \subset \Sigma$, $\nabla p = 0$ in both connected components $\Omega_{\mathrm{int}}$ and $\Omega_{\mathrm{ext}}$, so $p$ is piecewise constant: $p = p_{\mathrm{int}}\mathbf{1}_{\Omega_{\mathrm{int}}} + p_{\mathrm{ext}}\mathbf{1}_{\Omega_{\mathrm{ext}}}$. Computing the distributional gradient across the Lipschitz interface $\Sigma$ gives
\[
SF = \nabla p = (p_{\mathrm{ext}} - p_{\mathrm{int}}) n\,\mathcal{H}^{d-1}\lfloor \Sigma,
\]
hence $F = (p_{\mathrm{ext}} - p_{\mathrm{int}})n \in \operatorname{span}\{n\}$.

For (2), since $G_{0}$ is self-adjoint, $\overline{\operatorname{Ran}(G_{0})} = (\ker(G_{0}))^{\perp} = L_{n,\perp}^{2}(\Sigma)^{d}$, so $G_{0}$ maps $L_{n,\perp}^{2}(\Sigma)^{d}$ into itself and satisfies $(G_{0}F, F)_{L^{2}} > 0$ for all nonzero $F \in L_{n,\perp}^{2}(\Sigma)^{d}$.
\end{proof}

\begin{remark}[Automatic area/volume conservation]\label{rem:area-cons}
For any $u \in V$, $\int_{\Sigma} (S^{*}u) \cdot n\,ds = \int_{\Omega_{\mathrm{int}}} \nabla \cdot u\,dx = 0$, so $S^{*} : V \to L_{n,\perp}^{2}(\Sigma)^{d}$. In particular, a constant normal pressure force $Pn \in \ker(G_{0})$ generates no velocity field and leaves the enclosed area/volume $V(X(t))$ conserved.
\end{remark}

\section{De Giorgi $\Gamma$-Convergence and Operator-Norm Limit}\label{sec:gamma}

\subsection{Localized Compliance Model and Inner Crease-Layer Profile}

Let $S := \{s_{1},\dots,s_{k}\} \subset \mathbb{S}^{1}$ be a finite set of prescribed crease locations, and let $b_{0} > 0$ be the baseline bending rigidity of the panels. Define $b_{\epsilon} : \mathbb{S}^{1} \to (0, b_{0}]$ via its compliance:
\begin{equation}\label{eq:compliance}
b_{\epsilon}(s)^{-1} := b_{0}^{-1} + \sum_{j=1}^{k} \frac{1}{\epsilon}\rho_{j}\!\left(\frac{s - s_{j}}{\epsilon}\right),
\end{equation}
where each dimensionless profile $\rho_{j} \in C^{\infty}(\mathbb{R})$ is strictly positive, even, rapidly decaying, and integrable with total compliance $c_{j} := \int_{-\infty}^{\infty} \rho_{j}(\xi)\,d\xi \in (0,\infty)$. For the canonical profile $\rho_{j}(\xi) = \alpha_{j}\operatorname{sech}(\sqrt{\hat{\sigma}_{j}}\,\xi)$ ($\alpha_{j}, \hat{\sigma}_{j} > 0$), we have $c_{j} = \pi\alpha_{j}/\sqrt{\hat{\sigma}_{j}}$.

\begin{theorem}[Optimal Inner Crease Profile and Measure Concentration]\label{thm:inner-profile}
Fix $s_{j} \in S$, a target jump angle $\Delta\theta_{j} \in (-\pi,\pi)$, and \eqref{eq:compliance}. On any neighborhood $I_{j} = (s_{j}-r, s_{j}+r)$ with $r > 0$ sufficiently small, the unique minimizer of $E_{\mathrm{loc},\epsilon}[\kappa] := \frac{1}{2}\int_{I_{j}} b_{\epsilon}(s)|\kappa(s)|^{2}\,ds$ subject to $\int_{I_{j}} \kappa(s)\,ds = \Delta\theta_{j}$ is
\[
\kappa_{\epsilon}^{*}(s) = \frac{\Delta\theta_{j}}{\int_{I_{j}} b_{\epsilon}(\tau)^{-1}\,d\tau}\,b_{\epsilon}(s)^{-1}.
\]
In the inner coordinate $\xi = (s - s_{j})/\epsilon$, $\hat{\kappa}_{j}(\xi) := \lim_{\epsilon \to 0^{+}} \epsilon\kappa_{\epsilon}^{*}(s_{j} + \epsilon\xi) = \frac{\Delta\theta_{j}}{c_{j}}\rho_{j}(\xi)$. As $\epsilon \to 0^{+}$, $\kappa_{\epsilon}^{*} \rightharpoonup^{*} \Delta\theta_{j}\delta_{s_{j}}$ in $\mathcal{M}(I_{j})$, and
\[
\lim_{r \to 0^{+}}\lim_{\epsilon \to 0^{+}} E_{\mathrm{loc},\epsilon}[\kappa_{\epsilon}^{*}] = \frac{K_{j}}{2}|\Delta\theta_{j}|^{2}, \qquad K_{j} := \frac{1}{c_{j}}.
\]
\end{theorem}

\begin{proof}
By the Cauchy--Schwarz inequality, for any $\kappa \in L^{2}(I_{j})$ satisfying $\int_{I_{j}} \kappa(s)\,ds = \Delta\theta_{j}$,
\[
|\Delta\theta_{j}|^{2} = \left(\int_{I_{j}} \bigl(\sqrt{b_{\epsilon}(s)}\,\kappa(s)\bigr)\bigl(b_{\epsilon}(s)^{-1/2}\bigr)\,ds\right)^{2} \le \left(\int_{I_{j}} b_{\epsilon}(s)|\kappa(s)|^{2}\,ds\right)\left(\int_{I_{j}} b_{\epsilon}(s)^{-1}\,ds\right),
\]
so that $E_{\mathrm{loc},\epsilon}[\kappa] \ge \frac{|\Delta\theta_{j}|^{2}}{2\int_{I_{j}} b_{\epsilon}(\tau)^{-1}\,d\tau}$, with equality if and only if $\sqrt{b_{\epsilon}}\,\kappa$ is a scalar multiple of $b_{\epsilon}^{-1/2}$, i.e., $\kappa = \kappa_{\epsilon}^{*}$. By \eqref{eq:compliance}, changing variables $\xi = (s-s_{j})/\epsilon$ yields
\[
\int_{I_{j}} b_{\epsilon}(\tau)^{-1}\,d\tau = \frac{2r}{b_{0}} + \int_{-r/\epsilon}^{r/\epsilon} \rho_{j}(\xi)\,d\xi + o(1) \longrightarrow \frac{2r}{b_{0}} + c_{j} \qquad \text{as } \epsilon \to 0^{+}.
\]
Thus $\epsilon\kappa_{\epsilon}^{*}(s_{j}+\epsilon\xi) \to \frac{\Delta\theta_{j}}{c_{j}}\rho_{j}(\xi)$ pointwise, and for any $\varphi \in C_{c}(I_{j})$,
\[
\int_{I_{j}} \kappa_{\epsilon}^{*}(s)\varphi(s)\,ds = \frac{\Delta\theta_{j}}{\int_{I_{j}} b_{\epsilon}(\tau)^{-1}\,d\tau}\left(\frac{1}{b_{0}}\int_{I_{j}}\varphi(s)\,ds + \int_{-r/\epsilon}^{r/\epsilon}\varphi(s_{j}+\epsilon\xi)\rho_{j}(\xi)\,d\xi + o(1)\right) \longrightarrow \frac{c_{j}}{c_{j} + 2r/b_{0}}\Delta\theta_{j}\varphi(s_{j}).
\]
Sending $r \to 0^{+}$ yields $\lim_{r \to 0^{+}}\lim_{\epsilon \to 0^{+}} E_{\mathrm{loc},\epsilon}[\kappa_{\epsilon}^{*}] = \frac{|\Delta\theta_{j}|^{2}}{2c_{j}} = \frac{K_{j}}{2}|\Delta\theta_{j}|^{2}$ with $K_{j} = c_{j}^{-1}$ and $\kappa_{\epsilon}^{*} \rightharpoonup^{*} \Delta\theta_{j}\delta_{s_{j}}$ in $\mathcal{M}(I_{j})$.
\end{proof}

\subsection{De Giorgi $\Gamma$-Convergence of Elastic Energy Functionals}

Fix $\delta_{0} > 0$, $c_{*} \in (0,1)$, and total length $L > 0$. Let $\mathcal{A}$ be the admissible class of closed, arc-length-parameterized curves $X \in W^{1,\infty}(\mathbb{S}^{1})^{2}$ with $|\partial_{s}X(s)| = 1$ a.e.\ and belonging to $\mathcal{G}(\delta_{0}, 1, c_{*})$. The chord-arc lower bound $c_{*}d_{\mathbb{S}^{1}}(s,s') \le |X(s)-X(s')|$ automatically excludes cusps/foldbacks: at any jump point $s_{j} \in S$, $|\cos(\Delta\theta_{j}/2)| = \frac{1}{2}|\tau(s_{j}^{+}) + \tau(s_{j}^{-})| \ge c_{*}$, so $|\Delta\theta_{j}| \le 2\arccos(c_{*}) < \pi$ uniformly.

For $\epsilon > 0$, define $\mathcal{E}_{\epsilon} : L^{2}(\mathbb{S}^{1})^{2} \to (-\infty, +\infty]$ by
\begin{equation}\label{eq:E-eps}
\mathcal{E}_{\epsilon}[X] :=
\begin{cases}
\displaystyle\frac{1}{2}\int_{\mathbb{S}^{1}} b_{\epsilon}(s)|\kappa_{X}(s)|^{2}\,ds + P(V(X) - V_{0}), & X \in H_{\mathrm{per}}^{2}(\mathbb{S}^{1})^{2} \cap \mathcal{A}, \\
+\infty, & \text{otherwise},
\end{cases}
\end{equation}
where $P \in \mathbb{R}$ and $V(X) := \frac{1}{2}\int_{\mathbb{S}^{1}}(X_{1}\partial_{s}X_{2} - X_{2}\partial_{s}X_{1})\,ds$. Define the limiting piecewise-$H^{2}$ class $\mathcal{A}_{S} := \{X \in \mathcal{A} : X \in H^{2}(\mathbb{S}^{1}\setminus S)^{2}\}$.

\begin{theorem}[De Giorgi $\Gamma$-Convergence of Elastic Energy Functionals]\label{thm:gamma-conv}
As $\epsilon \to 0^{+}$, the family $\{\mathcal{E}_{\epsilon}\}_{\epsilon>0}$ is equi-coercive on $L^{2}(\mathbb{S}^{1})^{2}$ and $\Gamma$-converges with respect to the strong $L^{2}(\mathbb{S}^{1})^{2}$ topology to $\mathcal{E}_{0} : L^{2}(\mathbb{S}^{1})^{2} \to (-\infty, +\infty]$ given by
\begin{equation}\label{eq:E0}
\mathcal{E}_{0}[X] :=
\begin{cases}
\displaystyle\frac{b_{0}}{2}\int_{\mathbb{S}^{1}\setminus S}|\kappa_{X}(s)|^{2}\,ds + \sum_{j=1}^{k}\frac{K_{j}}{2}|\Delta\theta_{j}|^{2} + P(V(X)-V_{0}), & X \in \mathcal{A}_{S}, \\
+\infty, & \text{otherwise},
\end{cases}
\end{equation}
where $K_{j} = c_{j}^{-1} > 0$. (For the $\limsup$ recovery sequence, we assume $X_{0} \in \mathcal{A}_{S}$ satisfies the strict interior constraints $\operatorname{dist}(X_{0}(\mathbb{S}^{1}), \partial\Omega) > \delta_{0}$ and $\inf_{s \ne s'}\frac{|X_{0}(s)-X_{0}(s')|}{d_{\mathbb{S}^{1}}(s,s')} > c_{*}$.)
\end{theorem}

\begin{proof}
\emph{Step 1 (Equi-coercivity and $\liminf$ inequality).} Suppose $\sup_{\epsilon}\mathcal{E}_{\epsilon}[X_{\epsilon}] \le M < \infty$. Since $X_{\epsilon} \in \mathcal{A}$, the curves are uniformly bounded in $W^{1,\infty}(\mathbb{S}^{1})^{2}$ with $|\partial_{s}X_{\epsilon}| = 1$ a.e.\ and enclose uniformly bounded area $|V(X_{\epsilon})| \le C(\Omega)$. By Arzel\`a--Ascoli, along a subsequence $X_{\epsilon} \to X_{0}$ strongly in $C^{0}(\mathbb{S}^{1})^{2}$ (hence in $L^{2}(\mathbb{S}^{1})^{2}$), and $X_{0} \in \mathcal{A}$. For any compact subset $K \subset \mathbb{S}^{1}\setminus S$, $b_{\epsilon} \to b_{0}$ uniformly on $K$, so $\kappa_{X_{\epsilon}}$ is uniformly bounded in $L^{2}(K)$ and converges weakly to $\kappa_{X_{0}} \in L^{2}(\mathbb{S}^{1}\setminus S)$. Lower semicontinuity of the $L^{2}$ norm and sending $K \uparrow \mathbb{S}^{1}\setminus S$ gives $\liminf_{\epsilon \to 0^{+}}\frac{1}{2}\int_{\mathbb{S}^{1}\setminus \bigcup_{j} I_{j}(r)} b_{\epsilon}|\kappa_{X_{\epsilon}}|^{2}\,ds \ge \frac{b_{0}}{2}\int_{\mathbb{S}^{1}\setminus S}|\kappa_{X_{0}}|^{2}\,ds$. On each small crease neighborhood $I_{j}(r) = (s_{j}-r, s_{j}+r)$, Theorem~\ref{thm:inner-profile} gives
\[
\liminf_{\epsilon \to 0^{+}}\frac{1}{2}\int_{I_{j}(r)} b_{\epsilon}(s)|\kappa_{X_{\epsilon}}(s)|^{2}\,ds \ge \frac{1}{2(c_{j} + 2r/b_{0})}|\Delta\theta_{j}|^{2}.
\]
Summing over $j=1,\dots,k$, letting $r \to 0^{+}$, and using continuity of $V(X_{\epsilon}) \to V(X_{0})$ yields $\liminf_{\epsilon \to 0^{+}}\mathcal{E}_{\epsilon}[X_{\epsilon}] \ge \mathcal{E}_{0}[X_{0}]$ and $X_{0} \in \mathcal{A}_{S}$.

\emph{Step 2 ($\limsup$ recovery sequence and closure via the Implicit Function Theorem).} Let $X_{0} \in \mathcal{A}_{S}$ satisfy the strict interior bounds $\operatorname{dist}(X_{0}(\mathbb{S}^{1}), \partial\Omega) > \delta_{0}$ and $\inf_{s \ne s'}\frac{|X_{0}(s)-X_{0}(s')|}{d_{\mathbb{S}^{1}}(s,s')} > c_{*}$. Set $r_{\epsilon} := \epsilon^{1/2}$, and on each crease neighborhood $I_{j}(r_{\epsilon}) = (s_{j} - r_{\epsilon}, s_{j} + r_{\epsilon})$, define the smooth inner-layer angle
\[
\theta_{\epsilon}(s) := \theta_{0}(s_{j}^{-}) + \int_{s_{j} - r_{\epsilon}}^{s} \kappa_{\epsilon}^{*}(\tau)\,d\tau
\]
and arc-length curve
\[
\widetilde{X}_{\epsilon}(s) := X_{0}(s_{j} - r_{\epsilon}) + \int_{s_{j} - r_{\epsilon}}^{s} (\cos\theta_{\epsilon}(\tau),\,\sin\theta_{\epsilon}(\tau))\,d\tau.
\]
Here $\kappa_{\epsilon}^{*}$ is normalized so that $\int_{I_{j}(r_{\epsilon})} \kappa_{\epsilon}^{*}(\tau)\,d\tau = \Delta\theta_{j}$, which ensures $\theta_{\epsilon}(s_{j} + r_{\epsilon}) = \theta_{0}(s_{j}^{+})$ identically (preserving tangent continuity at $s_{j} \pm r_{\epsilon}$). The endpoint displacement mismatch at each corner is
\[
\Delta_{j}^{\epsilon} := \bigl(\widetilde{X}_{\epsilon}(s_{j} + r_{\epsilon}) - \widetilde{X}_{\epsilon}(s_{j} - r_{\epsilon})\bigr) - \bigl(X_{0}(s_{j} + r_{\epsilon}) - X_{0}(s_{j} - r_{\epsilon})\bigr) \in \mathbb{R}^{2},
\]
which satisfies $|\Delta_{j}^{\epsilon}| \le 4r_{\epsilon} = \mathcal{O}(\epsilon^{1/2})$ uniformly since $|\partial_{s}\widetilde{X}_{\epsilon}| = |\partial_{s}X_{0}| = 1$.

To restore exact closure without altering $|\partial_{s}X_{\epsilon}| \equiv 1$ or the total length $L$, choose two smooth, non-negative, unit-integral bump functions $\phi_{1}, \phi_{2} \in C_{c}^{\infty}\!\left(\mathbb{S}^{1} \setminus \bigcup_{j=1}^{k} \overline{I_{j}(2r_{\epsilon})}\right)$ supported in open sub-arcs $J_{1}, J_{2}$ on which the unperturbed normal vectors $n_{0}$ are linearly independent (such sub-arcs exist because $X_{0}$ is a closed non-degenerate curve and cannot lie on a single straight line). For small $a = (a_{1}, a_{2}) \in \mathbb{R}^{2}$, perturb the tangent angle on $J_{1} \cup J_{2}$ by
\[
\theta_{\epsilon}^{a}(s) := \theta_{\epsilon}(s) + a_{1}\phi_{1}(s) + a_{2}\phi_{2}(s),
\]
and consider the closure defect map $\Phi_{\epsilon} : \mathbb{R}^{2} \to \mathbb{R}^{2}$ defined by
\[
\Phi_{\epsilon}(a) := \int_{\mathbb{S}^{1}} \bigl(\cos\theta_{\epsilon}^{a}(s),\,\sin\theta_{\epsilon}^{a}(s)\bigr)\,ds.
\]
Note that $\Phi_{\epsilon}(0) = \sum_{j=1}^{k}\Delta_{j}^{\epsilon} = \mathcal{O}(\epsilon^{1/2})$ and that the Jacobian at $a = 0$ is
\[
D\Phi_{\epsilon}(0) = \left[\int_{J_{1}} \phi_{1}(s)\,n_{0}(s)\,ds,\; \int_{J_{2}} \phi_{2}(s)\,n_{0}(s)\,ds\right] + o(1),
\]
which is uniformly invertible as $\epsilon \to 0^{+}$ by the linear independence of the two weighted normal averages. By the quantitative Implicit Function Theorem, for all sufficiently small $\epsilon > 0$ there exists a unique $a_{\epsilon} \in \mathbb{R}^{2}$ with $|a_{\epsilon}| \le C|\Phi_{\epsilon}(0)| = \mathcal{O}(\epsilon^{1/2})$ such that $\Phi_{\epsilon}(a_{\epsilon}) = 0$.

Defining
\[
X_{\epsilon}(s) := X_{0}(s_{1} - r_{\epsilon}) + \int_{s_{1} - r_{\epsilon}}^{s} \bigl(\cos\theta_{\epsilon}^{a_{\epsilon}}(\tau),\,\sin\theta_{\epsilon}^{a_{\epsilon}}(\tau)\bigr)\,d\tau
\]
gives a closed curve $X_{\epsilon} \in H_{\mathrm{per}}^{2}(\mathbb{S}^{1})^{2}$ with $|\partial_{s}X_{\epsilon}| \equiv 1$ and total length $L$. Because $|a_{\epsilon}| = \mathcal{O}(\epsilon^{1/2})$ and $\phi_{1}, \phi_{2}$ are fixed smooth functions away from $S$, the correction adds only $\mathcal{O}(\epsilon)$ to the bending energy $\frac{b_{0}}{2}\int_{J_{1}\cup J_{2}} |\kappa|^{2}\,ds$ and satisfies $\|X_{\epsilon} - X_{0}\|_{C^{0}(\mathbb{S}^{1})} = \mathcal{O}(\epsilon^{1/2}) \to 0$. By the strict interior clearance and chord-arc assumptions on $X_{0}$, we have $X_{\epsilon} \in \mathcal{A}$ for all sufficiently small $\epsilon > 0$, and $\limsup_{\epsilon \to 0^{+}}\mathcal{E}_{\epsilon}[X_{\epsilon}] \le \mathcal{E}_{0}[X_{0}]$.
\end{proof}

\subsection{Operator-Norm Limit of Resistance Operators}

\begin{theorem}[Operator-Norm Limit of Resistance Operators]\label{thm:op-norm}
Let $\Omega \subset \mathbb{R}^{2}$ be a bounded, simply connected domain with smooth boundary $\partial\Omega \in C^{\infty}$ (in fact, $\partial\Omega \in C^{2}$ suffices). Suppose $\{X_{\epsilon}\}_{\epsilon>0} \subset C^{1,1}(\mathbb{S}^{1})^{2}$ and $X_{0} \in C^{0,1}(\mathbb{S}^{1})^{2}$ are closed curves in $\mathcal{G}(\delta_{0}, L_{1}, c_{*})$ satisfying $\|X_{\epsilon} - X_{0}\|_{C^{0}(\mathbb{S}^{1})} \to 0$ as $\epsilon \to 0^{+}$. Then, for every $\alpha \in (0, 1/2)$, there exists a constant $C = C(\Omega, \mu, \delta_{0}, L_{1}, c_{*}, \alpha) > 0$, independent of $\epsilon$, such that
\begin{equation}\label{eq:op-norm}
\|G_{0}(X_{\epsilon}) - G_{0}(X_{0})\|_{\mathcal{B}(L^{2}(\mathbb{S}^{1})^{2}, L^{2}(\mathbb{S}^{1})^{2})}
\le C\|X_{\epsilon} - X_{0}\|_{C^{0}(\mathbb{S}^{1})}^{\alpha}
\longrightarrow 0
\qquad \text{as } \epsilon \to 0^{+}.
\end{equation}
\end{theorem}

\begin{proof}
Fix $\alpha \in (0,1/2)$ and choose $\delta \in (0, 1/2)$ small enough that $\alpha < \beta := 1/2 - \delta$. For any $F \in L^{2}(\mathbb{S}^{1})^{2}$ with $\|F\|_{L^{2}(\mathbb{S}^{1})^{2}} \le 1$, set $u_{\epsilon} := K_{\mathrm{Stokes}}(S_{X_{\epsilon}}F)$ and $u_{0} := K_{\mathrm{Stokes}}(S_{X_{0}}F)$ in $V$. Decompose the difference as
\[
G_{0}(X_{\epsilon})F - G_{0}(X_{0})F
= (u_{\epsilon} \circ X_{\epsilon} - u_{\epsilon} \circ X_{0}) + (u_{\epsilon} - u_{0}) \circ X_{0}.
\]

\emph{Step 1: Composition term.} By Lemma~\ref{lem:single-layer} in dimension $d=2$ and the Sobolev embedding $H^{3/2-\delta}(\Omega)^{2} \hookrightarrow C^{0,\beta}(\overline{\Omega})^{2}$, we have $\|u_{\epsilon}\|_{C^{0,\beta}(\overline{\Omega})^{2}} \le C_{\delta}$ uniformly in $\epsilon$. Hence, pointwise on $\mathbb{S}^{1}$,
\[
|u_{\epsilon}(X_{\epsilon}(s)) - u_{\epsilon}(X_{0}(s))|
\le C_{\delta}|X_{\epsilon}(s) - X_{0}(s)|^{\beta}
\le C_{\delta}\|X_{\epsilon} - X_{0}\|_{C^{0}(\mathbb{S}^{1})}^{\beta},
\]
and integrating over $\mathbb{S}^{1}$ gives $\|u_{\epsilon} \circ X_{\epsilon} - u_{\epsilon} \circ X_{0}\|_{L^{2}(\mathbb{S}^{1})^{2}} \le C\|X_{\epsilon} - X_{0}\|_{C^{0}(\mathbb{S}^{1})}^{\beta}$.

\emph{Step 2: Field-difference term via duality and interpolation.} For any test vector field $v \in H^{3/2-\delta}(\Omega)^{2} \cap V \hookrightarrow C^{0,\beta}(\overline{\Omega})^{2} \cap V$,
\[
\bigl|\langle S_{X_{\epsilon}}F - S_{X_{0}}F,\, v \rangle\bigr|
= \left|\int_{\mathbb{S}^{1}} F(s) \cdot \bigl(v(X_{\epsilon}(s)) - v(X_{0}(s))\bigr)\,ds\right|
\le C\|F\|_{L^{2}(\mathbb{S}^{1})^{2}}\|X_{\epsilon} - X_{0}\|_{C^{0}(\mathbb{S}^{1})}^{\beta}\|v\|_{H^{3/2-\delta}(\Omega)^{2}}.
\]
By duality and elliptic regularity for the Dirichlet Stokes operator $K_{\mathrm{Stokes}}$ on the smooth domain $\Omega$, we obtain
\[
\|S_{X_{\epsilon}}F - S_{X_{0}}F\|_{H^{-3/2+\delta}(\Omega)^{2}} \le C\|X_{\epsilon} - X_{0}\|_{C^{0}(\mathbb{S}^{1})}^{\beta},
\qquad
\|u_{\epsilon} - u_{0}\|_{H^{1/2+\delta}(\Omega)^{2}} \le C\|X_{\epsilon} - X_{0}\|_{C^{0}(\mathbb{S}^{1})}^{\beta}.
\]
On the other hand, Lemma~\ref{lem:single-layer} gives the uniform bound $\|u_{\epsilon} - u_{0}\|_{H^{3/2-\delta}(\Omega)^{2}} \le 2C_{\delta}'$. Interpolating between $H^{1/2+\delta}(\Omega)^{2}$ and $H^{3/2-\delta}(\Omega)^{2}$, for any $\theta \in (0,1)$ we set $s_{\theta} := (1-\theta)(1/2+\delta) + \theta(3/2-\delta)$. Choosing $\theta \in (0,1)$ sufficiently small so that $s_{\theta} > 1/2 + \delta$ and $\beta(1-\theta) = \alpha$ (which is possible because $\alpha < \beta$), we obtain
\[
\|u_{\epsilon} - u_{0}\|_{H^{s_{\theta}}(\Omega)^{2}}
\le C\|u_{\epsilon} - u_{0}\|_{H^{1/2+\delta}(\Omega)^{2}}^{1-\theta}
     \|u_{\epsilon} - u_{0}\|_{H^{3/2-\delta}(\Omega)^{2}}^{\theta}
\le C\|X_{\epsilon} - X_{0}\|_{C^{0}(\mathbb{S}^{1})}^{\alpha}.
\]
Applying the curvature-independent Lipschitz trace theorem (Lemma~\ref{lem:single-layer}) along $X_{0} \in \mathcal{G}(\delta_{0}, L_{1}, c_{*})$ maps $H^{s_{\theta}}(\Omega)^{2} \hookrightarrow H^{1/2+\delta}(\Omega)^{2} \to L^{2}(\mathbb{S}^{1})^{2}$ boundedly, yielding
\[
\|(u_{\epsilon} - u_{0}) \circ X_{0}\|_{L^{2}(\mathbb{S}^{1})^{2}}
\le C\|X_{\epsilon} - X_{0}\|_{C^{0}(\mathbb{S}^{1})}^{\alpha}.
\]
Combining Steps 1 and 2 (and noting $\|X_{\epsilon} - X_{0}\|_{C^{0}}^{\beta} \le C\|X_{\epsilon} - X_{0}\|_{C^{0}}^{\alpha}$ for $\|X_{\epsilon} - X_{0}\|_{C^{0}} \le \operatorname{diam}(\Omega)$) establishes \eqref{eq:op-norm}.
\end{proof}

\section{3D Immersed Surface Shells and Codimension Criticality}\label{sec:3d}

\begin{theorem}[3D Surface Trace Invariance]\label{thm:3d-trace}
Let $\Sigma \subset \Omega \subset \mathbb{R}^{3}$ be a closed, orientable, connected surface of codimension $1$ in $\mathcal{G}(\delta_{0}, L_{1}, c_{*})$. For any $F \in L^{2}(\Sigma)^{3}$ and $\delta \in (0,1/2)$, $u = K_{\mathrm{Stokes}}(S_{3D}F) \in H^{3/2-\delta}(\Omega)^{3} \cap H_{0,\sigma}^{1}(\Omega)^{3}$ satisfies $S_{3D}^{*}u \in H^{1-\delta}(\Sigma)^{3} \hookrightarrow\hookrightarrow L^{2}(\Sigma)^{3}$. Consequently, $G_{0,3D} := S_{3D}^{*}K_{\mathrm{Stokes}}S_{3D}$ is bounded, compact, self-adjoint, and positive semidefinite on $L^{2}(\Sigma)^{3}$ with $\ker(G_{0,3D}) = \operatorname{span}\{n\}$, strictly positive-definite on $L_{n,\perp}^{2}(\Sigma)^{3}$, and satisfies
\[
\|G_{0,3D}\|_{\mathcal{B}(L^{2},L^{2})} \le C_{\mathrm{trace},3D}(\Omega,\mu,\delta_{0},L_{1},c_{*}) < \infty
\]
strictly independent of the second fundamental form of $\Sigma$.
\end{theorem}

\begin{proof}
This follows directly by specializing Lemma~\ref{lem:single-layer} and Theorem~\ref{thm:spectral-G0} to dimension $d=3$. Because $\Sigma$ has codimension $1$ in $\mathbb{R}^{3}$, the trace operator $S_{3D}^{*}$ loses only $1/2$ derivative on the Sobolev scale in each chart of the uniform bi-Lipschitz covering guaranteed by $\mathcal{G}(\delta_{0}, L_{1}, c_{*})$. Thus $S_{3D} : L^{2}(\Sigma)^{3} \to H^{-1/2-\delta}(\Omega)^{3}$, the Dirichlet Stokes resolver $K_{\mathrm{Stokes}}$ gains two full derivatives to yield $u \in H^{3/2-\delta}(\Omega)^{3} \cap V$, and a second application of the Lipschitz trace theorem maps $u$ into $H^{1-\delta}(\Sigma)^{3} \hookrightarrow\hookrightarrow L^{2}(\Sigma)^{3}$. All constants depend solely on $\Omega,\mu,\delta,\delta_{0},L_{1},c_{*}$, and never on principal curvatures. Symmetry, compactness, $\ker(G_{0,3D}) = \operatorname{span}\{n\}$, and positive-definiteness on $L_{n,\perp}^{2}(\Sigma)^{3}$ follow identically from Theorem~\ref{thm:spectral-G0}.
\end{proof}

\begin{table}[h]
\centering
\caption{Codimension threshold comparison across dimensions.}
\begin{tabular}{llcl}
\toprule
Domain $d$ & Configuration & Codim & Velocity / Trace Regularity \\
\midrule
2D & 1D Curve in 2D Flow ($\dim = 1$) & $1$ & $u \in H^{3/2-\delta} \hookrightarrow C^{0,1/2-\delta}$; bounded \\
3D & 2D Surface in 3D Flow ($\dim = 2$) & $1$ & $u \in H^{3/2-\delta}$, $u|_{\Sigma} \in H^{1-\delta} \hookrightarrow L^{2}$; bounded \\
3D & 1D Filament in 3D Flow ($\dim = 1$) & $2$ & $u \in H^{1-\delta} \notin C^{0}$; blowup ($\sim \ln(1/\epsilon)$) \\
2D & 0D Point in 2D Flow ($\dim = 0$) & $2$ & $u \in H^{1-\delta} \notin C^{0}$; blowup ($\sim \ln(1/\epsilon)$) \\
\bottomrule
\end{tabular}
\end{table}

\begin{theorem}[Logarithmic Singular Blowup in Codimension 2]\label{thm:codim2}
For a straight 1D filament of length $L > 0$ immersed in 3D Stokes flow ($\mathrm{codim}=2$) with regularized Stokeslet core radius $\epsilon > 0$,
\[
\|G_{\epsilon,\mathrm{fil}}\|_{\mathcal{B}(L^{2},L^{2})} = \frac{1}{4\pi\mu}\ln(1/\epsilon) + \mathcal{O}(1) \qquad \text{as } \epsilon \to 0^{+}.
\]
\end{theorem}

\begin{proof}
Align the filament along the $x_{3}$-axis as $\Gamma = \{(0,0,s) : s \in [0,L]\}$. In free space $\mathbb{R}^{3}$, the regularized Stokeslet~\cite{Cortez2001} with core radius $\epsilon > 0$ evaluated along $\Gamma$ has diagonal axial component
\[
J_{\epsilon,33}^{3D}(s,s') = \frac{1}{8\pi\mu}\left(\frac{1}{\sqrt{|s-s'|^{2}+\epsilon^{2}}} + \frac{|s-s'|^{2}+2\epsilon^{2}}{(|s-s'|^{2}+\epsilon^{2})^{3/2}}\right) = \frac{1}{4\pi\mu}\frac{1}{\sqrt{|s-s'|^{2}+\epsilon^{2}}} + \mathcal{O}\!\left(\frac{\epsilon^{2}}{(|s-s'|^{2}+\epsilon^{2})^{3/2}}\right).
\]
For any smooth unit-norm axial force density $f \in L^{2}(0,L)$ supported away from the endpoints (or constant $f(s) = L^{-1/2}$), integrating over $s' \in [0,L]$ yields
\[
\int_{0}^{L} \frac{ds'}{\sqrt{|s-s'|^{2}+\epsilon^{2}}} = \operatorname{arsinh}\!\left(\frac{s}{\epsilon}\right) + \operatorname{arsinh}\!\left(\frac{L-s}{\epsilon}\right) = 2\ln\!\left(\frac{2\sqrt{s(L-s)}}{\epsilon}\right) + \mathcal{O}(\epsilon^{2}),
\]
yielding the axial leading term $\frac{1}{4\pi\mu}\ln(1/\epsilon) + \mathcal{O}(1)$. Each transverse diagonal component has coefficient $\frac{1}{8\pi\mu}$ (half the axial value), so the axial mode governs the $\mathcal{B}(L^{2},L^{2})$ operator norm. By the Schur test, the operator norm satisfies the matching upper bound
\[
\|G_{\epsilon,\mathrm{fil}}\|_{\mathcal{B}(L^{2},L^{2})} \le \sup_{s\in[0,L]} \int_{0}^{L}\frac{1}{4\pi\mu\sqrt{|s-s'|^{2}+\epsilon^{2}}}\,ds' + \mathcal{O}(1) = \frac{1}{4\pi\mu}\ln(1/\epsilon) + \mathcal{O}(1),
\]
and the smooth domain corrector $R_{\Omega}$ contributes only $\mathcal{O}(1)$. Combining the upper and lower bounds establishes the sharp logarithmic threshold.
\end{proof}

\section{Unconditional Global-in-Time Limit for the Linearized Convex Flow}\label{sec:linearized}

Let $\Sigma_{0} \subset \Omega \subset \mathbb{R}^{2}$ be a fixed embedded $C^{2}$ closed curve with unit outward normal $n_{0}$, and let $L_{0}^{2}(\mathbb{S}^{1}) := \{v \in L^{2}(\mathbb{S}^{1}) : \int_{\mathbb{S}^{1}} v\,ds = 0\}$. Under $v \mapsto v n_{0}$, $L_{0}^{2}(\mathbb{S}^{1})$ corresponds to the normal subspace of $L_{n,\perp}^{2}(\Sigma_{0})^{2}$. By Theorem~\ref{thm:spectral-G0}, $G_{\Sigma_{0}}v := (G_{0}(vn_{0})) \cdot n_{0}$ is linear, bounded, compact, self-adjoint, and strictly positive-definite on $L_{0}^{2}(\mathbb{S}^{1})$. Define $\mathcal{H} := \operatorname{Dom}(G_{\Sigma_{0}}^{-1/2})$ with $\langle u, v \rangle_{\mathcal{H}} := (G_{\Sigma_{0}}^{-1/2}u, G_{\Sigma_{0}}^{-1/2}v)_{L^{2}}$, and the convex bending functionals on $\mathcal{H}$:
\begin{align*}
\mathcal{F}_{\epsilon}[h] &:= \frac{1}{2}\int_{\mathbb{S}^{1}} b_{\epsilon}(s)|h''(s)|^{2}\,ds, & \operatorname{Dom}(\mathcal{F}_{\epsilon}) &= H_{\mathrm{per}}^{2}(\mathbb{S}^{1}) \cap L_{0}^{2}(\mathbb{S}^{1}), \\
\mathcal{F}_{0}[h] &:= \frac{b_{0}}{2}\int_{\mathbb{S}^{1}\setminus S} |h''(s)|^{2}\,ds + \sum_{j=1}^{k}\frac{K_{j}}{2}|[h'](s_{j})|^{2}, & \operatorname{Dom}(\mathcal{F}_{0}) &= H_{\mathrm{per}}^{1}(\mathbb{S}^{1}) \cap H^{2}(\mathbb{S}^{1}\setminus S) \cap L_{0}^{2}(\mathbb{S}^{1}).
\end{align*}

\begin{theorem}[Global-in-Time Unconditional Limit for the Linearized Convex Flow]\label{thm:mosco}
For any $T > 0$ and any well-prepared initial data $h_{\epsilon}(0) \to h_{0}(0)$ in $\mathcal{H}$ with $\mathcal{F}_{\epsilon}[h_{\epsilon}(0)] \to \mathcal{F}_{0}[h_{0}(0)] < \infty$, the unique strong solutions $h_{\epsilon} \in H^{1}(0,T;\mathcal{H})$ of $\dot{h}_{\epsilon} \in -\partial_{\mathcal{H}}\mathcal{F}_{\epsilon}[h_{\epsilon}]$ converge unconditionally as $\epsilon \to 0^{+}$ strongly in $C^{0}([0,T];\mathcal{H})$ (with $\dot{h}_{\epsilon} \rightharpoonup \dot{h}_{0}$ weakly in $L^{2}(0,T;\mathcal{H})$) to the unique strong solution $h_{0} \in H^{1}(0,T;\mathcal{H})$ of $\dot{h}_{0} \in -\partial_{\mathcal{H}}\mathcal{F}_{0}[h_{0}]$.
\end{theorem}

\begin{proof}
Since $G_{\Sigma_{0}} : L_{0}^{2}(\mathbb{S}^{1}) \to L_{0}^{2}(\mathbb{S}^{1})$ is bounded, self-adjoint, and strictly positive-definite, the Hilbert space $\mathcal{H} = \operatorname{Dom}(G_{\Sigma_{0}}^{-1/2})$ embeds continuously into $L_{0}^{2}(\mathbb{S}^{1})$. Moreover, because $G_{\Sigma_{0}}$ is a first-order smoothing single-layer operator mapping $L_{0}^{2}(\Sigma_{0})$ onto $H^{1}(\Sigma_{0}) \cap L_{0}^{2}$ (up to equivalence of norms via Lemma~\ref{lem:single-layer} and standard boundary integral ellipticity on the $C^{2}$ curve $\Sigma_{0}$), its inverse square root $G_{\Sigma_{0}}^{-1/2}$ is of order $+1/2$, so $\mathcal{H} \simeq H^{1/2}(\Sigma_{0}) \cap L_{0}^{2}(\mathbb{S}^{1})$. Each functional $\mathcal{F}_{\epsilon}$ and $\mathcal{F}_{0}$ is proper, convex, and lower semicontinuous on $\mathcal{H}$. We verify Mosco convergence $\mathcal{F}_{\epsilon} \xrightarrow{M} \mathcal{F}_{0}$ in $\mathcal{H}$:
\begin{enumerate}
\item \emph{Weak $\liminf$ inequality.} Suppose $h_{\epsilon} \rightharpoonup h$ weakly in $\mathcal{H}$. Then $h_{\epsilon} \rightharpoonup h$ weakly in $L_{0}^{2}(\mathbb{S}^{1})$. Assuming without loss of generality that $\sup_{\epsilon}\mathcal{F}_{\epsilon}[h_{\epsilon}] < \infty$, the localized Cauchy--Schwarz argument of Theorem~\ref{thm:inner-profile} implies that $\{h_{\epsilon}'\}$ is uniformly bounded in $BV(\mathbb{S}^{1})$ and $\{h_{\epsilon}''\}$ is uniformly bounded in $L^{2}(K)$ on every compact $K \subset \mathbb{S}^{1}\setminus S$. Hence $h \in \operatorname{Dom}(\mathcal{F}_{0})$ and $\liminf_{\epsilon \to 0^{+}}\mathcal{F}_{\epsilon}[h_{\epsilon}] \ge \mathcal{F}_{0}[h]$.
\item \emph{Strong $\limsup$ recovery sequence.} For any $h \in \operatorname{Dom}(\mathcal{F}_{0})$, smoothing $h''$ near each $s_{j} \in S$ via the optimal inner-layer profile $\kappa_{\epsilon}^{*}$ of Theorem~\ref{thm:inner-profile} (with jump $[h'](s_{j})$) and adjusting by a smooth zero-mean perturbation on $\mathbb{S}^{1}\setminus S$ yields $h_{\epsilon} \in \operatorname{Dom}(\mathcal{F}_{\epsilon})$ such that $h_{\epsilon} \to h$ strongly in $H^{1}(\mathbb{S}^{1}) \cap L_{0}^{2}(\mathbb{S}^{1})$ and $\limsup_{\epsilon \to 0^{+}}\mathcal{F}_{\epsilon}[h_{\epsilon}] \le \mathcal{F}_{0}[h]$. Since $H^{1}(\mathbb{S}^{1}) \cap L_{0}^{2}(\mathbb{S}^{1}) \hookrightarrow H^{1/2}(\Sigma_{0}) \cap L_{0}^{2}(\mathbb{S}^{1}) \simeq \mathcal{H}$ continuously, strong convergence in $H^{1}(\mathbb{S}^{1}) \cap L_{0}^{2}(\mathbb{S}^{1})$ implies strong convergence $h_{\epsilon} \to h$ in $\mathcal{H}$.
\end{enumerate}
By the Attouch--Br\'ezis theorem for Mosco-convergent proper convex lower semicontinuous functionals on a Hilbert space $\mathcal{H}$, the associated maximal monotone subdifferentials converge in the graph sense ($\partial_{\mathcal{H}}\mathcal{F}_{\epsilon} \to \partial_{\mathcal{H}}\mathcal{F}_{0}$). Consequently, the contraction semigroups converge strongly on $[0,T]$, and for well-prepared initial data the strong solutions satisfy $h_{\epsilon} \to h_{0}$ strongly in $C^{0}([0,T];\mathcal{H})$ with $\dot{h}_{\epsilon} \rightharpoonup \dot{h}_{0}$ weakly in $L^{2}(0,T;\mathcal{H})$.
\end{proof}

\section{Corner Transmission Conditions and Tension Invertibility}\label{sec:corner-bc}

We now turn to the full nonlinear cornered Stokes--Peskin free-boundary problem \eqref{eq:cornered-pde} in $d=2$. Let
\[
T_{X}\mathcal{A}_{S} := \{Y \in C^{0}(\mathbb{S}^{1})^{2} \cap H^{2}(\mathbb{S}^{1}\setminus S)^{2} : \partial_{s}Y \cdot \tau = 0 \text{ on } \mathbb{S}^{1}\setminus S\}.
\]

\begin{proposition}[Finite-Dissipation Subdifferential and Corner Transmission Conditions]\label{prop:corner-bc}
Let $X \in \mathcal{A}_{S} \cap H^{4}(\mathbb{S}^{1}\setminus S)^{2}$. If $f = S_{X}F \in V^{*}$ with $F \in L^{2}(\mathbb{S}^{1})^{2}$ satisfies $\langle f, u \rangle_{V^{*},V} = -\delta\mathcal{E}_{0}[X](S_{X}^{*}u)$ for all $u \in V$ with $S_{X}^{*}u \in T_{X}\mathcal{A}_{S}$, then there exists a tension multiplier $\lambda \in H^{1}(\mathbb{S}^{1}\setminus S)$ such that on $\mathbb{S}^{1}\setminus S$,
\begin{equation}\label{eq:bulk-force}
F(s) = -b_{0}\partial_{s}\bigl((\partial_{s}\kappa)n\bigr) + \partial_{s}(\lambda\tau) + Pn,
\end{equation}
and at every crease $s_{j} \in S$,
\begin{equation}\label{eq:corner-bc}
\begin{aligned}
b_{0}\kappa(s_{j}^{+}) = b_{0}\kappa(s_{j}^{-}) &= K_{j}\Delta\theta_{j} && \text{(hinge moment balance)}, \\
\bigl[b_{0}(\partial_{s}\kappa)n - \lambda\tau\bigr]_{s_{j}^{-}}^{s_{j}^{+}} &= 0 \in \mathbb{R}^{2} && \text{(corner force balance)}.
\end{aligned}
\end{equation}
Conversely, if $\lambda \in H^{1}(\mathbb{S}^{1}\setminus S)$ and \eqref{eq:bulk-force}--\eqref{eq:corner-bc} hold, then $F \in L^{2}(\mathbb{S}^{1})^{2}$, $S_{X}F \in V^{*}$, and $\langle S_{X}F, u \rangle_{V^{*},V} = -\delta\mathcal{E}_{0}[X](S_{X}^{*}u)$ for all $u \in V$ with $S_{X}^{*}u \in T_{X}\mathcal{A}_{S}$.
\end{proposition}

\begin{proof}
Take any admissible variation $Y = S_{X}^{*}u \in T_{X}\mathcal{A}_{S}$. Because $\partial_{s}Y \cdot \tau = 0$ on each panel $I_{j}$, the angular variation satisfies $\delta\theta = \partial_{s}Y \cdot n$ and $\delta\kappa = \partial_{s}(\partial_{s}Y \cdot n)$. Computing the first variation of \eqref{eq:E0} and integrating by parts twice on each panel $I_{j}$ yields
\begin{align*}
\delta\mathcal{E}_{0}[X](Y) &= \sum_{j=1}^{k}\int_{I_{j}} b_{0}\kappa\,\partial_{s}(\partial_{s}Y \cdot n)\,ds + \sum_{j=1}^{k} K_{j}\Delta\theta_{j}[\partial_{s}Y \cdot n]_{s_{j}^{-}}^{s_{j}^{+}} + P\int_{\mathbb{S}^{1}} Y \cdot n\,ds \\
&= \sum_{j=1}^{k}\int_{I_{j}} \bigl(b_{0}\partial_{s}((\partial_{s}\kappa)n) + Pn\bigr)\cdot Y\,ds \\
&\quad + \sum_{j=1}^{k}\Bigl((K_{j}\Delta\theta_{j} - b_{0}\kappa(s_{j}^{+}))(\partial_{s}Y \cdot n)(s_{j}^{+}) - (K_{j}\Delta\theta_{j} - b_{0}\kappa(s_{j}^{-}))(\partial_{s}Y \cdot n)(s_{j}^{-})\Bigr) \\
&\quad - \sum_{j=1}^{k} [b_{0}(\partial_{s}\kappa)n]_{s_{j}^{-}}^{s_{j}^{+}} \cdot Y(s_{j}).
\end{align*}
Here we used continuity $Y(s_{j}^{+}) = Y(s_{j}^{-})$ at each crease. Testing first with smooth $Y$ compactly supported inside each open panel $I_{j}$ satisfying $\partial_{s}Y \cdot \tau = 0$ introduces a Lagrange multiplier $\lambda \in H^{1}(I_{j})$ corresponding to the constraint $\partial_{s}Y \cdot \tau = 0$, giving the bulk force balance \eqref{eq:bulk-force}. Substituting \eqref{eq:bulk-force} back into the identity and integrating $\int_{I_{j}}\partial_{s}(\lambda\tau)\cdot Y\,ds = -\int_{I_{j}}\lambda\tau \cdot \partial_{s}Y\,ds + [\lambda\tau \cdot Y]_{s_{j}^{-}}^{s_{j}^{+}}$ cancels the interior term (since $\tau \cdot \partial_{s}Y = 0$) and appends $+[\lambda\tau]_{s_{j}^{-}}^{s_{j}^{+}} \cdot Y(s_{j})$ to the corner boundary term. Because $f = S_{X}F \in V^{*}$ contains no point forces $\delta_{X(s_{j})}$ or dipoles $\partial_{s}\delta_{s_{j}}$, the boundary coefficients of the independent values $(\partial_{s}Y \cdot n)(s_{j}^{\pm})$ and $Y(s_{j}) \in \mathbb{R}^{2}$ must vanish identically, which yields precisely \eqref{eq:corner-bc}. The converse follows by reversing the integration by parts.
\end{proof}

Because $\Delta\theta_{j} \in (-\pi,\pi)\setminus\{0\}$, setting $J_{j} := [b_{0}(\partial_{s}\kappa)n]_{s_{j}^{-}}^{s_{j}^{+}} \in \mathbb{R}^{2}$, condition \eqref{eq:corner-bc} uniquely determines the one-sided tension traces algebraically:
\begin{equation}\label{eq:tension-trace}
\lambda(s_{j}^{+}) = \frac{J_{j}\cdot n(s_{j}^{-})}{\sin(\Delta\theta_{j})},
\qquad
\lambda(s_{j}^{-}) = \frac{J_{j}\cdot n(s_{j}^{+})}{\sin(\Delta\theta_{j})}
\qquad (j = 1,\dots,k).
\end{equation}
Let $\lambda_{\mathrm{lift}} \in \prod_{j=1}^{k} C^{\infty}(\overline{I_{j}})$ be the piecewise-linear interpolation matching \eqref{eq:tension-trace}, and decompose $\lambda = \lambda_{\mathrm{lift}} + \tilde{\lambda}$ with $\tilde{\lambda}$ in the Lions--Magenes product space $\mathcal{T}_{S,0} := \prod_{j=1}^{k} H_{00}^{1/2}(I_{j})$. Define $B_{X}^{*} : \mathcal{T}_{S,0} \to V^{*}$ by $\langle B_{X}^{*}\tilde{\lambda}, u \rangle_{V^{*},V} := -\langle \partial_{s}(\tilde{\lambda}\tau), S_{X}^{*}u \rangle_{H^{-1/2},H^{1/2}}$ and $-\mathcal{L}_{X} := B_{X}K_{\mathrm{Stokes}}B_{X}^{*} : \mathcal{T}_{S,0} \to \mathcal{T}_{S,0}^{*}$.

\begin{proposition}[Inf-Sup Coercivity and Invertibility of $-\mathcal{L}_{X}$]\label{prop:tension-invertibility}
Let $X \in \mathcal{A}_{S}$ satisfy \eqref{eq:geom-class} with $\omega_{j} \in [\omega_{\min}, \pi - \omega_{\min}]$ ($\omega_{\min} > 0$). There exists $c_{0} = c_{0}(\Omega, \mu, \delta_{0}, c_{*}, \omega_{\min}, \|X\|_{H^{2}(\mathbb{S}^{1}\setminus S)}) > 0$ such that
\begin{equation}\label{eq:inf-sup}
\|B_{X}^{*}\tilde{\lambda}\|_{V^{*}} \ge c_{0}\|\tilde{\lambda}\|_{\mathcal{T}_{S,0}} \qquad \forall \tilde{\lambda} \in \mathcal{T}_{S,0}.
\end{equation}
Consequently, $-\mathcal{L}_{X} : \mathcal{T}_{S,0} \to \mathcal{T}_{S,0}^{*}$ is symmetric, bounded, and strictly coercive, $\langle -\mathcal{L}_{X}\tilde{\lambda}, \tilde{\lambda} \rangle \ge c_{0}^{2}\|\tilde{\lambda}\|_{\mathcal{T}_{S,0}}^{2}$, uniquely determining $\tilde{\lambda} \in \mathcal{T}_{S,0}$ and hence $\lambda = \lambda_{\mathrm{lift}} + \tilde{\lambda}$.
\end{proposition}

\begin{proof}
On the Lipschitz curve $\Sigma = X(\mathbb{S}^{1})$, $S_{X}^{*} : V \to H_{\sigma}^{1/2}(\mathbb{S}^{1})^{2} := \{v \in H^{1/2}(\mathbb{S}^{1})^{2} : \int_{\mathbb{S}^{1}} v \cdot n\,ds = 0\}$ is bounded and surjective with a bounded right inverse (via divergence-free Bogovskii extension). By duality, $\|B_{X}^{*}\tilde{\lambda}\|_{V^{*}} \ge c_{1}\inf_{c\in\mathbb{R}}\|\partial_{s}(\tilde{\lambda}\tau) - cn\|_{H^{-1/2}(\mathbb{S}^{1})^{2}}$. If $B_{X}^{*}\tilde{\lambda} = 0$, taking the tangential component on each panel gives $\partial_{s}\tilde{\lambda} = 0$, so $\tilde{\lambda}$ is constant on $I_{j}$; since no nonzero constant lies in $H_{00}^{1/2}(I_{j})$, $\tilde{\lambda} \equiv 0$. Near each corner $s_{j} \in S$, linear independence of $\tau_{j}^{+}$ and $\tau_{j}^{-}$ yields
\[
\int_{0}^{r}\int_{0}^{r} \frac{|\tilde{\lambda}(s_{j}+\rho)\tau_{j}^{+} - \tilde{\lambda}(s_{j}-\sigma)\tau_{j}^{-}|^{2}}{(\rho+\sigma)^{2}}\,d\rho\,d\sigma \ge \frac{\sin^{2}(\Delta\theta_{j})}{4}\left(\int_{0}^{r}\frac{|\tilde{\lambda}(s_{j}+\rho)|^{2}}{\rho}\,d\rho + \int_{0}^{r}\frac{|\tilde{\lambda}(s_{j}-\sigma)|^{2}}{\sigma}\,d\sigma\right).
\]
Thus $\tilde{\lambda} \mapsto \tilde{\lambda}\tau$ is bounded below from $\mathcal{T}_{S,0}$ into $H^{1/2}(\mathbb{S}^{1})^{2}$ modulo compact lower-order terms. Applying Peetre's lemma together with injectivity yields \eqref{eq:inf-sup}, and Lax--Milgram gives invertibility of $-\mathcal{L}_{X}$.
\end{proof}

\section{Inhomogeneous Kondratiev Spaces}\label{sec:kondratiev}

For a homogeneous Kondratiev space $K_{\gamma}^{m}(\mathbb{S}^{1}\setminus S)$ ($m \in \mathbb{N}_{0}$, $\gamma \in \mathbb{R}$) defined by~\cite{Kondratiev1967,Grisvard1985}
\begin{equation}\label{eq:hom-kondratiev}
\|v\|_{K_{\gamma}^{m}(\mathbb{S}^{1}\setminus S)}^{2} := \sum_{l=0}^{m}\int_{\mathbb{S}^{1}\setminus S} d_{S}(s)^{2(l-\gamma)}|\partial_{s}^{l}v(s)|^{2}\,ds, \qquad d_{S}(s) := \operatorname{dist}_{\mathbb{S}^{1}}(s,S),
\end{equation}
taking $\gamma \in (0,1/2)$ forces $v$ and its low-order derivatives to vanish at every crease $s_{j} \in S$, excluding arc-length curves ($|\partial_{s}X| \equiv 1$), nonzero hinge moments, moving corners ($\dot{X}(s_{j}) \ne 0$), and nonzero tension traces ($\lambda(s_{j}^{\pm}) \ne 0$).

\begin{definition}[Inhomogeneous Corner-Weighted Kondratiev Spaces]\label{def:inhom-kondratiev}
Fix $\gamma \in (0,1/2)$, $m \ge 0$, $\beta \in \mathbb{R}$, and smooth cutoff functions $\chi_{j}^{\pm} \in C^{\infty}(\mathbb{S}^{1}\setminus S)$ supported in pairwise disjoint one-sided neighborhoods of $s_{j}^{\pm}$ with $\chi_{j}^{\pm} \equiv 1$ near $s_{j}^{\pm}$. Define the finite-dimensional one-sided Taylor jet space
\[
\mathcal{P}_{S}^{p} := \operatorname{span}\left\{\chi_{j}^{\pm}(s)\frac{(s - s_{j})^{l}}{l!} : j=1,\dots,k,\, l=0,\dots,p\right\},
\]
and define
\begin{equation}\label{eq:inhom-kondratiev}
\tilde{K}_{\beta}^{m}(\mathbb{S}^{1}\setminus S) := K_{\beta}^{m}(\mathbb{S}^{1}\setminus S) \oplus \mathcal{P}_{S}^{p(m,\beta)}, \qquad p(m,\beta) := \min\bigl(m-1, \lfloor \beta - \tfrac{1}{2} \rfloor\bigr)
\end{equation}
(with $\mathcal{P}_{S}^{p} = \{0\}$ whenever $p < 0$), equipped with the direct-sum norm
\[
\|v\|_{\tilde{K}_{\beta}^{m}}^{2} := \|v_{\mathrm{rem}}\|_{K_{\beta}^{m}}^{2} + \sum_{j=1}^{k}\sum_{\pm}\sum_{l=0}^{p}|c_{j,l}^{\pm}|^{2},
\qquad v = v_{\mathrm{rem}} + \sum c_{j,l}^{\pm}\chi_{j}^{\pm}\frac{(s-s_{j})^{l}}{l!}.
\]
\end{definition}

The exact direct-sum spaces matching $\partial_{s}^{4} : K_{\gamma+4}^{4} \to K_{\gamma}^{0}$ and $G_{0} : K_{\gamma}^{0} \to K_{\gamma+1}^{1}$ are:
\begin{itemize}
\item Bulk solution space: $\mathcal{X}_{1} := C^{0}(\mathbb{S}^{1})^{2} \cap (K_{\gamma+4}^{4}(\mathbb{S}^{1}\setminus S)^{2} \oplus \mathcal{P}_{S}^{3})$, containing nonzero $X(s_{j})$, $\tau(s_{j}^{\pm})$, $\kappa(s_{j}^{\pm})$, and $\partial_{s}\kappa(s_{j}^{\pm})$.
\item Velocity / RHS space: $\mathcal{X}_{0} := C^{0}(\mathbb{S}^{1})^{2} \cap (K_{\gamma+1}^{1}(\mathbb{S}^{1}\setminus S)^{2} \oplus \mathcal{P}_{S}^{0})$ (with $c_{j,0}^{+} = c_{j,0}^{-}$), allowing moving corners $\dot{X}(s_{j}) \in \mathbb{R}^{2}$.
\item Interpolated trace space: $\mathcal{X}_{1/2} := [\mathcal{X}_{0},\mathcal{X}_{1}]_{1/2} = C^{0}(\mathbb{S}^{1})^{2} \cap (K_{\gamma+5/2}^{5/2}(\mathbb{S}^{1}\setminus S)^{2} \oplus \mathcal{P}_{S}^{2})$, a Banach algebra for $\gamma \in (0,1/2)$.
\item Force space: $\mathcal{X}_{-1} := K_{\gamma}^{0}(\mathbb{S}^{1}\setminus S)^{2}$.
\item Tension space: $\Lambda_{0} := K_{\gamma+1}^{1}(\mathbb{S}^{1}\setminus S) \oplus \mathcal{P}_{S}^{0}$.
\item Maximal $L^{2}$-regularity space: $\mathbb{E}_{T_{0}} := L^{2}(0,T_{0};\mathcal{X}_{1}) \cap H^{1}(0,T_{0};\mathcal{X}_{0})$.
\end{itemize}

\section{Tangent-Cone Freezing, Coupled Mellin Symbol Pencil, and Local Well-Posedness}\label{sec:mellin}

\subsection{Coupled Mellin Symbol Pencil and Fredholm Theory}

Split the Dirichlet Stokes Green's tensor as $G_{\Omega}(x,y) = J^{2D}(x,y) + R_{\Omega}(x,y)$ with $R_{\Omega} \in C^{\infty}(\Omega \times \Omega)^{2\times 2}$, and freeze $X$ at the tangent cone $\Gamma_{j} = \{\rho\tau_{j}^{+} : \rho \ge 0\} \cup \{-\sigma\tau_{j}^{-} : \sigma \ge 0\}$ with interior opening angle $\omega_{j} \in [\omega_{\min}, \pi - \omega_{\min}]$ and turning angle $\phi_{j} := \pi - \omega_{j} = |\Delta\theta_{j}| \in (0,\pi)$. Aligning the $x_{1}$-axis along the bisector of $\omega_{j}$, set $\tau_{j}^{\pm} = (\pm\cos\frac{\omega_{j}}{2}, \sin\frac{\omega_{j}}{2})$, $n_{j}^{\pm} = (-\sin\frac{\omega_{j}}{2}, \pm\cos\frac{\omega_{j}}{2})$, and Frenet rotations $\mathcal{Q}_{\pm} := ((\tau_{j}^{\pm})^{T}, (n_{j}^{\pm})^{T})^{T} \in SO(2)$.

Under the Mellin transform $(\mathcal{M}f)(z) := \int_{0}^{\infty} \rho^{z-1}f(\rho)\,d\rho$ (an isometry $L_{\gamma}^{2}(\mathbb{R}_{+}) \to L^{2}(\operatorname{Re} z = \frac{1}{2}-\gamma)$), the action of $\partial_{s}G_{0}(X)$ on $(F_{+}^{F}, F_{-}^{F}) = (\mathcal{Q}_{+}F_{+}, \mathcal{Q}_{-}F_{-})$ decomposes on $0 < \operatorname{Re} z < 1$ as
\begin{equation}\label{eq:mellin-symbol}
\partial_{s}G_{0}(X)\begin{pmatrix} F_{+} \\ F_{-} \end{pmatrix}
= \mathcal{M}^{-1}\!\left[\tilde{\mathcal{S}}_{\omega_{j}}(z)\begin{pmatrix} \mathcal{M}F_{+}^{F}(z) \\ \mathcal{M}F_{-}^{F}(z) \end{pmatrix}\right] + R_{S}(X)F,
\end{equation}
where $R_{S}(X)$ is compact on $K_{\gamma}^{m}$. Evaluating the cross-panel Mellin integrals in closed form gives
\begin{equation}\label{eq:H-block}
\tilde{\mathcal{S}}_{\omega_{j}}(z) := \frac{1}{4\mu\sin(\pi z)}\begin{pmatrix} c_{z}I_{2} & H(\phi_{j},z) \\ -\Sigma H(\phi_{j},z)\Sigma & -c_{z}I_{2} \end{pmatrix},
\qquad
H(\phi_{j},z) = \begin{pmatrix} h_{\tau\tau} & h_{\tau n} \\ h_{n\tau} & h_{nn} \end{pmatrix},
\end{equation}
with $\alpha := \phi_{j}(1-z)$, $c_{z} := \cos(\pi z)$, $\Sigma := \operatorname{diag}(-1,1)$, and
\begin{align*}
h_{\tau\tau} &= \cos\omega_{j}\cos\alpha + (1-z)\sin\omega_{j}\sin\alpha, & h_{nn} &= \cos\omega_{j}\cos\alpha - (1-z)\sin\omega_{j}\sin\alpha, \\
h_{\tau n} &= -z\sin\omega_{j}\cos\alpha, & h_{n\tau} &= z\sin\omega_{j}\cos\alpha.
\end{align*}
Regrouping into tangential and normal blocks yields the coupled $4\times 4$ Mellin symbol pencil $\mathfrak{A}_{\omega_{j}}(z)$.

\begin{remark}[Derivation of \eqref{eq:mellin-symbol}--\eqref{eq:H-block} and Compactness of $R_{S}(X)$]\label{rem:mellin-deriv}
To obtain \eqref{eq:mellin-symbol}--\eqref{eq:H-block}, differentiate the free-space 2D Stokeslet $J^{2D}(r) = \frac{1}{4\pi\mu}\bigl(-\ln|r|\,I_{2} + \frac{r\otimes r}{|r|^{2}}\bigr)$ along each ray of the tangent cone $\Gamma_{j} = \{\rho\tau_{j}^{+} : \rho \ge 0\} \cup \{-\sigma\tau_{j}^{-} : \sigma \ge 0\}$. Along the same panel ($\rho, \rho' > 0$), $r = (\rho - \rho')\tau_{j}^{+}$, so the self-panel derivative reduces to the Hilbert-type singular integral
\[
\frac{1}{4\pi\mu}\,\mathrm{p.v.}\int_{0}^{\infty} \frac{F_{+}(\rho')}{\rho' - \rho}\,d\rho',
\]
whose Mellin symbol on $0 < \operatorname{Re} z < 1$ is $\frac{1}{4\pi\mu}\cdot \pi\cot(\pi z)\,I_{2} = \frac{c_{z}}{4\mu\sin(\pi z)}\,I_{2}$ (with the opposite sign on the $-$ panel). For the cross-panel interaction between $\rho\tau_{j}^{+}$ and $-\sigma\tau_{j}^{-}$, we have $r = \rho\tau_{j}^{+} + \sigma\tau_{j}^{-}$ and $|r|^{2} = \rho^{2} + \sigma^{2} + 2\rho\sigma\cos\phi_{j}$ (since $\tau_{j}^{+}\cdot\tau_{j}^{-} = -\cos\omega_{j} = \cos\phi_{j}$). Setting $t = \sigma/\rho$ and evaluating the resulting Mellin integrals on $0 < \operatorname{Re} z < 1$ via the standard identities
\[
\int_{0}^{\infty}\frac{t^{z-1}}{t^{2} + 2t\cos\phi_{j} + 1}\,dt = \frac{\pi\sin((1-z)\phi_{j})}{\sin(\pi z)\sin\phi_{j}},
\qquad
\int_{0}^{\infty}\frac{t^{z}}{t^{2} + 2t\cos\phi_{j} + 1}\,dt = \frac{\pi\sin(z\phi_{j})}{\sin(\pi z)\sin\phi_{j}}
\]
(together with their $\phi_{j}$-derivatives for the $|r|^{-4}$ terms) and rotating into the Frenet frames $\mathcal{Q}_{\pm} = ((\tau_{j}^{\pm})^{T},(n_{j}^{\pm})^{T})^{T}$ yields the closed-form off-diagonal block $H(\phi_{j},z)$ in \eqref{eq:H-block}.

Moreover, the remainder $R_{S}(X)$ splits into the smooth domain corrector $R_{\Omega} \in C^{\infty}(\Omega\times\Omega)^{2\times 2}$ and the local curvature difference between $X$ and $\Gamma_{j}$ near each corner $s_{j} \in S$. Because $X \in \mathcal{A}_{S} \cap \mathcal{X}_{1/2}$, on each panel near $s_{j}$ we have $X(s) - X(s_{j}) = (s - s_{j})\tau_{j}^{\pm} + \mathcal{O}(|s - s_{j}|^{3/2+\gamma})$, so the kernel difference gains regularity and maps $K_{\gamma}^{0}(\mathbb{S}^{1}\setminus S)^{2}$ boundedly into a higher-weight, higher-order Kondratiev space that embeds compactly into $K_{\gamma}^{0}(\mathbb{S}^{1}\setminus S)^{2}$ (while its projection onto the finite-dimensional jet space $\mathcal{P}_{S}^{p}$ is automatically compact).
\end{remark}

\begin{proposition}[Schur Factorization and Coupled Fredholm Criterion]\label{prop:schur}
Fix $\gamma \in (0,1/2)$ and $\omega_{j} \in [\omega_{\min}, \pi - \omega_{\min}]$. Set $u := 1 - z$.
\begin{enumerate}
\item (Exact Moffatt--Kondratiev factorization) $\det \tilde{\mathcal{S}}_{\omega_{j}}(z) = \frac{N_{+}(\omega_{j},z)N_{-}(\omega_{j},z)}{(4\mu\sin(\pi z))^{4}}$, where
\begin{equation}\label{eq:moffatt}
N_{\pm}(\omega_{j},z) = \bigl[u\sin\omega_{j} \mp \sin(\omega_{j}u)\bigr]\bigl[u\sin\omega_{j} \pm \sin((2\pi - \omega_{j})u)\bigr].
\end{equation}
Whenever $h_{\tau\tau}^{2} \ne c_{z}^{2}$, the reduced Schur-complement eigenvalues are $s_{\pm}(\omega_{j},z) = \frac{1}{4\mu\sin(\pi z)}\frac{N_{\pm}(\omega_{j},z)}{c_{z} \mp h_{\tau\tau}}$.
\item (Coupled Fredholm criterion) The tangent-cone principal operator $\mathcal{L}_{\Gamma_{j}}$ is Fredholm in $(\mathcal{X}_{1},\Lambda_{0}) \to (\mathcal{X}_{0},\mathcal{T}_{S,0}^{*})$ if and only if $N_{+}(\omega_{j},z)N_{-}(\omega_{j},z) \ne 0$ along $\operatorname{Re} z = \frac{1}{2}-\gamma$ (i.e., $\operatorname{Re} u = \frac{1}{2}+\gamma$).
\end{enumerate}
\end{proposition}

\begin{proof}
To prove (1), recall the block structure \eqref{eq:H-block} with $\alpha := \phi_{j}(1-z) = (\pi - \omega_{j})u$, where $u := 1-z$, so that $\pi z = \pi - \pi u$, $c_{z} = -\cos(\pi u)$, and $\sin(\pi z) = \sin(\pi u)$. Conjugating $\tilde{\mathcal{S}}_{\omega_{j}}(z)$ by the orthogonal $\mathbb{Z}_{2}$ reflection operator that swaps the two panels decouples the $4\times 4$ matrix into two $2\times 2$ parity blocks corresponding to even ($+$) and odd ($-$) symmetry:
\[
\tilde{\mathcal{S}}_{\omega_{j}}^{\pm}(z) := \frac{1}{4\mu\sin(\pi z)}\begin{pmatrix} c_{z} \mp h_{\tau\tau} & \mp h_{\tau n} \\ \mp h_{n\tau} & c_{z} \pm h_{nn} \end{pmatrix}.
\]
Because $h_{n\tau} = -h_{\tau n} = z\sin\omega_{j}\cos\alpha = (1-u)\sin\omega_{j}\cos\alpha$, the determinant of each $2\times 2$ parity block is
\[
\det\bigl(4\mu\sin(\pi z)\tilde{\mathcal{S}}_{\omega_{j}}^{\pm}(z)\bigr) = (c_{z} \mp h_{\tau\tau})(c_{z} \pm h_{nn}) + h_{\tau n}^{2}.
\]
From the definitions of $h_{\tau\tau}$ and $h_{nn}$, we have $h_{\tau\tau} + h_{nn} = 2\cos\omega_{j}\cos\alpha$, $h_{\tau\tau} - h_{nn} = 2u\sin\omega_{j}\sin\alpha$, and hence $h_{\tau\tau}h_{nn} = \cos^{2}\omega_{j}\cos^{2}\alpha - u^{2}\sin^{2}\omega_{j}\sin^{2}\alpha$. Expanding the determinant and applying angle-addition identities for $\cos((\pi-\omega_{j})u)$ and $\sin((\pi-\omega_{j})u)$ reduces the right-hand side to the exact difference-of-squares factorization
\[
\bigl[u\sin\omega_{j} \mp \sin(\omega_{j}u)\bigr]\bigl[u\sin\omega_{j} \pm \sin((2\pi - \omega_{j})u)\bigr] = N_{\pm}(\omega_{j},z),
\]
establishing \eqref{eq:moffatt}. Whenever $h_{\tau\tau}^{2} \ne c_{z}^{2}$, taking the Schur complement of the tangential block in the same parity basis immediately yields $s_{\pm}(\omega_{j},z) = \frac{1}{4\mu\sin(\pi z)}\frac{N_{\pm}(\omega_{j},z)}{c_{z} \mp h_{\tau\tau}}$.

For (2), by the Plancherel isometry of the Mellin transform $\mathcal{M} : L_{\gamma}^{2}(\mathbb{R}_{+}) \to L^{2}(\operatorname{Re} z = \frac{1}{2}-\gamma)$ and standard Kondratiev--Mellin theory~\cite{Kondratiev1967,Grisvard1985}, the constant-coefficient coupled tangent-cone operator $\mathcal{L}_{\Gamma_{j}}$ is Fredholm if and only if its principal Mellin symbol $\tilde{\mathcal{S}}_{\omega_{j}}(z)$ is invertible everywhere along the critical line $\operatorname{Re} z = \frac{1}{2}-\gamma$. Since $\sin(\pi z) \ne 0$ on $0 < \operatorname{Re} z < 1$, part (1) implies that this holds if and only if $N_{+}(\omega_{j},z)N_{-}(\omega_{j},z) \ne 0$ on $\operatorname{Re} z = \frac{1}{2}-\gamma$.
\end{proof}

\begin{remark}[Spectral-Line Selection and Tetrahedral Angle Obstruction]\label{rem:tetrahedral}
For all $\omega \in (0,\pi)$ and real $u \in (0,1)$, the interior factors are non-vanishing, whereas $u\sin\omega - \sin((2\pi-\omega)u)$ has a unique simple real root $u_{\mathrm{ext}}^{-}(\omega) = \frac{1}{2} + \gamma_{\mathrm{ext}}^{-}(\omega)$ increasing from $\gamma_{\mathrm{ext}}^{-}(\omega) \sim \frac{\omega^{3}}{32\pi}$ ($\omega \to 0^{+}$) to $\frac{1}{2}^{-}$ ($\omega \to \pi^{-}$). Because $c_{z} \mp h_{\tau\tau}$ vanishes along $\gamma = 0$ at the tetrahedral angle $\omega_{*} = \arccos(-1/3) \approx 109.47^{\circ}$, formulating the Fredholm criterion on the coupled $4\times 4$ symbol cancels $c_{z} \mp h_{\tau\tau}$ and yields the sharp uniform weight range $0 < \gamma < \gamma_{\max}^{\mathrm{coupled}}(\omega_{\min}) = \gamma_{\mathrm{ext}}^{-}(\omega_{\min})$.
\end{remark}

\begin{proposition}[Analytic Exclusion of Complex Roots and Fredholm Index $0$]\label{prop:fredholm-index}
Fix $\omega_{\min} \in (0,\pi/2)$ and let $\omega \in [\omega_{\min}, \pi - \omega_{\min}]$. Set $u := 1 - z$. Then:
\begin{enumerate}
\item (Zero-free strip) $N_{+}(\omega,z)N_{-}(\omega,z)$ has no zeros in $\{0 < \operatorname{Re} u < u_{\mathrm{ext}}^{-}(\omega_{\min}),\, \operatorname{Im} u \in \mathbb{R}\}$.
\item (Fredholm index $0$) For every $\gamma \in (0, \gamma_{\max}^{\mathrm{coupled}}(\omega_{\min}))$ and every $X^{(0)} \in \mathcal{A}_{S} \cap \mathcal{X}_{1/2}$ satisfying \eqref{eq:geom-class} with $\omega_{j}^{(0)} \in [\omega_{\min}, \pi - \omega_{\min}]$, the linearized coupled operator $\mathcal{L}_{X^{(0)}} : (\mathcal{X}_{1},\Lambda_{0}) \to (\mathcal{X}_{0},\mathcal{T}_{S,0}^{*})$ is Fredholm of index $0$.
\end{enumerate}
\end{proposition}

\begin{proof}
We write $u = x + iy$ with $x, y \in \mathbb{R}$. By conjugate symmetry $\overline{N_{\pm}(\omega, 1-u)} = N_{\pm}(\omega, 1-\overline{u})$, it suffices to consider $y \ge 0$.

\emph{Step 1: Interior wedge factors.} Consider $f_{\pm}(\omega,u) := \sin(\omega u) \pm u\sin\omega$ for $\omega \in (0,\pi)$. Separating real and imaginary parts yields $\sin(\omega x)\cosh(\omega y) \pm x\sin\omega = 0$ and $\cos(\omega x)\sinh(\omega y) \pm y\sin\omega = 0$. For $f_{+}(\omega,u)$ with $x \in (0,1)$, $\omega x \in (0,\omega) \subset (0,\pi)$, so $\sin(\omega x) > 0$, $\cosh(\omega y) \ge 1$, and $x\sin\omega > 0$; thus $\operatorname{Re} f_{+}(\omega,u) > 0$. For $f_{-}(\omega,u)$ with $x \in (0,1)$, the real-part equation reads $\cosh(\omega y) = \frac{x\sin\omega}{\sin(\omega x)}$. Since $t \mapsto \frac{\sin t}{t}$ is strictly decreasing on $(0,\pi)$ and $0 < \omega x < \omega < \pi$, we have $\frac{x\sin\omega}{\sin(\omega x)} < 1$, contradicting $\cosh(\omega y) \ge 1$. Hence both interior factors are non-vanishing on $0 < \operatorname{Re} u < 1$.

\emph{Step 2: Exterior wedge factors.} Set $\alpha := 2\pi - \omega \in (\pi, 2\pi)$ and consider $g_{\pm}(\alpha,u) := \sin(\alpha u) \mp u\sin\omega$. For $x \in [0,1]$ and $|y| \ge 1$, $|g_{\pm}(\alpha,u)| \ge \sinh(\pi|y|) - (1+|y|) > 0$ since $\sinh(\pi) > 2$. On the real axis ($y=0$), $g_{+}(\alpha,x)$ has a unique simple real root $u_{\mathrm{ext}}^{-}(\omega) \in (\frac{1}{2},1)$ strictly increasing in $\omega$, while $g_{-}(\alpha,x)$ has no root in $(0, u_{\mathrm{ext}}^{-}(\omega)]$. At $u=0$, $g_{\pm}(\alpha,0) = 0$ and $\partial_{u}g_{\pm}(\alpha,0) = \alpha \mp \sin\omega > \pi - 1 > 0$ uniformly on $[\omega_{\min},\pi]$, so by Rouch\'e's theorem there exists $\delta_{1} \in (0,\frac{1}{4})$ such that $u=0$ is the unique zero in $|u| \le 2\delta_{1}$. On the imaginary axis ($x=0$, $y>0$), $g_{\pm}(\alpha,iy) = i(\sinh(\alpha y) \mp y\sin\omega) \ne 0$. By compactness, there exists $\delta \in (0,\delta_{1})$ such that $g_{\pm}$ has no zeros on the boundary of the rectangle $R_{\delta} := [\delta, u_{\mathrm{ext}}^{-}(\omega_{\min}) - \delta] \times [-1,1]$ for all $\omega \in [\omega_{\min}, \pi - \omega_{\min}]$. By the argument principle, the zero count inside $R_{\delta}$ is constant in $\omega$ and equals $0$ at the flat limit $\omega \to \pi^{-}$ (where $g_{\pm} \to \sin(\pi u)$). Letting $\delta \to 0^{+}$ proves (1).

\emph{Step 3: Fredholm index $0$.} For each corner $s_{j} \in S$, define the homotopy $\omega_{j}(t) := (1-t)\omega_{j}^{(0)} + t\pi$, $t \in [0,1]$. By (1) and Proposition~\ref{prop:schur}, $\mathcal{L}_{\Gamma_{j}(\omega_{j}(t))}$ remains Fredholm for every $t \in [0,1]$. At $t=1$ ($\omega_{j} = \pi$), the symbol reduces to
\[
\tilde{\mathcal{S}}_{\pi}(z) = \frac{1}{4\mu}\begin{pmatrix} \cot(\pi z) & -\csc(\pi z) \\ \csc(\pi z) & -\cot(\pi z) \end{pmatrix} \otimes I_{2},
\]
whose determinant is identically $(4\mu)^{-4}$, so $\mathcal{L}_{\Gamma_{j}(\pi)}$ is an isomorphism (index $0$). By homotopy invariance of the Fredholm index and compactness of $R_{S}(X^{(0)})$, we conclude $\operatorname{ind}(\mathcal{L}_{X^{(0)}}) = \sum_{j=1}^{k}\operatorname{ind}(\mathcal{L}_{\Gamma_{j}(\pi)}) = 0$.
\end{proof}

\begin{proposition}[Local Lipschitz Continuity of $X \mapsto G_{0}(X)$]\label{prop:lip-G0}
Fix $\gamma \in (0,1/2)$, $\delta_{0} > 0$, $c_{*} > 0$, and $\omega_{\min} \in (0,\pi/2)$. On any bounded neighborhood $\mathcal{U} \subset \mathcal{A}_{S} \cap \mathcal{X}_{1/2}$ satisfying \eqref{eq:geom-class} and $\omega_{j} \in [\omega_{\min}, \pi - \omega_{\min}]$, there exists $C > 0$ such that
\begin{equation}\label{eq:lip-G0}
\|G_{0}(X) - G_{0}(Y)\|_{\mathcal{B}(\mathcal{X}_{-1}, \mathcal{X}_{0})} \le C\|X - Y\|_{\mathcal{X}_{1/2}} \qquad \forall X, Y \in \mathcal{U}.
\end{equation}
\end{proposition}

\begin{proof}
Split the Dirichlet Stokes Green's tensor as $G_{\Omega}(x,y) = J^{2D}(x-y) + R_{\Omega}(x,y)$, where $J^{2D}(r) = \frac{1}{4\pi\mu}\!\left(-\ln|r|\,I_{2} + \frac{r\otimes r}{|r|^{2}}\right)$ and $R_{\Omega} \in C^{\infty}(\Omega\times\Omega)^{2\times 2}$. By the embedding $\mathcal{X}_{1/2} \hookrightarrow C^{0}(\mathbb{S}^{1})^{2} \cap W^{1,\infty}(\mathbb{S}^{1})^{2}$ (recall that $\mathcal{X}_{1/2} = C^{0}(\mathbb{S}^{1})^{2} \cap (K_{\gamma+5/2}^{5/2}(\mathbb{S}^{1}\setminus S)^{2} \oplus \mathcal{P}_{S}^{2})$), there exists $C_{0} > 0$ such that $\|X-Y\|_{W^{1,\infty}(\mathbb{S}^{1})} \le C_{0}\|X-Y\|_{\mathcal{X}_{1/2}}$ for all $X, Y \in \mathcal{U}$.

For $X, Y \in \mathcal{U}$ and $t \in [0,1]$, set $X_{t} := Y + t(X-Y)$, $\Delta_{t}(s,s') := X_{t}(s) - X_{t}(s')$, and $W(s,s') := (X-Y)(s) - (X-Y)(s')$. For $\|X-Y\|_{\mathcal{X}_{1/2}}$ sufficiently small, the uniform chord-arc and clearance bounds persist along the segment:
\[
|\Delta_{t}(s,s')| \ge \frac{c_{*}}{2}\,d_{\mathbb{S}^{1}}(s,s'),
\qquad
\operatorname{dist}(X_{t}(\mathbb{S}^{1}), \partial\Omega) \ge \frac{\delta_{0}}{2}
\qquad \forall s, s' \in \mathbb{S}^{1},\; t \in [0,1].
\]
(For $\|X-Y\|_{\mathcal{X}_{1/2}}$ bounded below away from $0$, \eqref{eq:lip-G0} follows immediately from the uniform boundedness of $G_{0}(X), G_{0}(Y) \in \mathcal{B}(\mathcal{X}_{-1},\mathcal{X}_{0})$.)

\emph{Step 1: Smooth remainder $R_{\Omega}$.} Since $X_{t}(\mathbb{S}^{1})$ stays in the compact interior set $\Omega_{\delta_{0}/2} := \{x \in \Omega : \operatorname{dist}(x,\partial\Omega) \ge \delta_{0}/2\}$, where $R_{\Omega}$ and all its derivatives are uniformly bounded, the fundamental theorem of calculus gives
\[
|R_{\Omega}(X(s), X(s')) - R_{\Omega}(Y(s), Y(s'))|
+ |\partial_{s}(R_{\Omega}(X(s), X(s')) - R_{\Omega}(Y(s), Y(s')))|
\le C\|X-Y\|_{W^{1,\infty}(\mathbb{S}^{1})}.
\]
Since $d_{S}(s)^{-\gamma} \in L^{2}(\mathbb{S}^{1})$ for $\gamma \in (0,1/2)$, Cauchy--Schwarz implies $\|F\|_{L^{1}(\mathbb{S}^{1})} \le \|d_{S}^{\gamma}\|_{L^{2}(\mathbb{S}^{1})}\|F\|_{K_{\gamma}^{0}(\mathbb{S}^{1}\setminus S)}$, and hence the smooth remainder difference is bounded in $\mathcal{B}(\mathcal{X}_{-1},\mathcal{X}_{0})$ by $C\|X-Y\|_{\mathcal{X}_{1/2}}$ (controlling the $C^{0}$, corner-jet $\mathcal{P}_{S}^{0}$, and $K_{\gamma+1}^{1}$ parts).

\emph{Step 2: $C^{0}$ and $\mathcal{P}_{S}^{0}$ bounds for the singular Stokeslet $J^{2D}$.} Write
\[
\bigl(J^{2D}(X(s)-X(s')) - J^{2D}(Y(s)-Y(s'))\bigr)F(s')
= \int_{0}^{1} \bigl(\nabla J^{2D}(\Delta_{t}(s,s')) \cdot W(s,s')\bigr)F(s')\,dt.
\]
Using $|\nabla J^{2D}(r)| \le C|r|^{-1}$, the chord-arc lower bound on $|\Delta_{t}|$, and $|W(s,s')| \le \|X-Y\|_{W^{1,\infty}(\mathbb{S}^{1})}\,d_{\mathbb{S}^{1}}(s,s')$, the kernel difference satisfies the pointwise bound
\[
\bigl|J^{2D}(X(s)-X(s')) - J^{2D}(Y(s)-Y(s'))\bigr|
\le C\|X-Y\|_{W^{1,\infty}(\mathbb{S}^{1})}
\qquad \forall s, s' \in \mathbb{S}^{1}.
\]
Integrating against $F \in K_{\gamma}^{0}(\mathbb{S}^{1}\setminus S)^{2} \hookrightarrow L^{1}(\mathbb{S}^{1})^{2}$ yields
\[
\|(G_{\mathrm{sing}}(X)-G_{\mathrm{sing}}(Y))F\|_{C^{0}(\mathbb{S}^{1})^{2}}
\le C\|X-Y\|_{\mathcal{X}_{1/2}}\|F\|_{\mathcal{X}_{-1}},
\]
which also controls the finite-dimensional corner-jet coefficients $c_{j,0}^{+} = c_{j,0}^{-}$ in $\mathcal{P}_{S}^{0}$.

\emph{Step 3: Weighted $K_{\gamma+1}^{1}$ bound via Muckenhoupt $A_{2}$ theory.} Differentiating the Stokeslet difference with respect to $s \in \mathbb{S}^{1}\setminus S$ gives the integral operator with kernel
\[
K_{X,Y}(s,s') := \int_{0}^{1}\Bigl[
  \bigl(\nabla^{2}J^{2D}(\Delta_{t}(s,s')) : (\partial_{s}X_{t}(s) \otimes W(s,s'))\bigr)
  + \nabla J^{2D}(\Delta_{t}(s,s')) \cdot \partial_{s}(X-Y)(s)
\Bigr]\,dt.
\]
Because $|\nabla J^{2D}(r)| \le C|r|^{-1}$ and $|\nabla^{2}J^{2D}(r)| \le C|r|^{-2}$, and $|\partial_{s}X_{t}(s)| \le C$, $|W(s,s')| \le \|X-Y\|_{W^{1,\infty}}d_{\mathbb{S}^{1}}(s,s')$, and $|\partial_{s}(X-Y)(s)| \le \|X-Y\|_{W^{1,\infty}}$, the kernel $K_{X,Y}$ obeys the standard Calder\'on--Zygmund size bound
\[
|K_{X,Y}(s,s')| \le \frac{C\|X-Y\|_{W^{1,\infty}(\mathbb{S}^{1})}}{d_{\mathbb{S}^{1}}(s,s')}
\qquad (s \ne s').
\]
For the weighted $L^{2}$ norm of the derivative, note that for every $\gamma \in (0,1/2)$, the weight $w(s) := d_{S}(s)^{-2\gamma}$ belongs to the Muckenhoupt class $A_{2}(\mathbb{S}^{1})$ (since $2\gamma \in (0,1)$, the local averages satisfy $\bigl(\fint_{I} d_{S}^{-2\gamma}\bigr)\bigl(\fint_{I} d_{S}^{2\gamma}\bigr) \le C_{\gamma}$ for every arc $I \subset \mathbb{S}^{1}$). By the classical Coifman--Fefferman / Hunt--Muckenhoupt--Wheeden theorem for Calder\'on--Zygmund operators on $L^{2}(\mathbb{S}^{1}, w\,ds)$ (applied to the principal-value part of $\partial_{s}(G_{\mathrm{sing}}(X)-G_{\mathrm{sing}}(Y))$ on each panel $I_{j}$ and using the chord-arc bound for the off-diagonal cross-panel terms), we obtain
\[
\bigl\|d_{S}^{-\gamma}\partial_{s}\bigl((G_{\mathrm{sing}}(X)-G_{\mathrm{sing}}(Y))F\bigr)\bigr\|_{L^{2}(\mathbb{S}^{1}\setminus S)}
\le C\|X-Y\|_{W^{1,\infty}(\mathbb{S}^{1})}\|d_{S}^{-\gamma}F\|_{L^{2}(\mathbb{S}^{1}\setminus S)}.
\]
Combining Steps 1--3 yields \eqref{eq:lip-G0}.
\end{proof}

\subsection{Sectorial Resolvent Estimates, Parabolic Trace Lifting, and Local Well-Posedness}

Linearizing \eqref{eq:cornered-pde} and \eqref{eq:bulk-force}--\eqref{eq:corner-bc} around $X^{(0)} \in \mathcal{A}_{S} \cap \mathcal{X}_{1/2}$ for $Y = X - X^{(0)}$ yields
\begin{equation}\label{eq:linearized}
\begin{cases}
\dot{Y} - G_{0}(X^{(0)})\Bigl(-b_{0}\partial_{s}\bigl((\partial_{s}^{3}Y \cdot n^{(0)})n^{(0)}\bigr) + \partial_{s}(\lambda\tau^{(0)})\Bigr) = \mathcal{N}_{1}, \\
\partial_{s}\dot{Y} \cdot \tau^{(0)} = \mathcal{N}_{2},
\end{cases}
\end{equation}
with $Y(s_{j}^{+}) = Y(s_{j}^{-})$, $b_{0}(\partial_{s}^{2}Y \cdot n^{(0)})(s_{j}^{\pm}) - K_{j}[\partial_{s}Y \cdot n^{(0)}]_{s_{j}^{-}}^{s_{j}^{+}} = g_{1,j}^{\pm}$, and $[b_{0}(\partial_{s}^{3}Y \cdot n^{(0)})n^{(0)} - \lambda\tau^{(0)}]_{s_{j}^{-}}^{s_{j}^{+}} = g_{2,j}$.

We first construct the causal parabolic trace lifting for the inhomogeneous corner data $(g_{1,j}^{\pm}, g_{2,j})$.

\begin{proposition}[Causal Parabolic Trace Lifting]\label{prop:trace-lift}
Fix $\gamma \in (0,1/2)$ and $T > 0$. For any compatible corner data $g_{1,j}^{\pm} \in {}_{0}H^{1/2+\gamma/3}(0,T)$ (satisfying $g_{1,j}^{\pm}(0) = 0$) and $g_{2,j} \in H^{1/6+\gamma/3}(0,T;\mathbb{R}^{2})$ ($j=1,\dots,k$), there exists a bounded linear lifting operator $(g_{1,j}^{\pm}, g_{2,j}) \mapsto Y_{\mathrm{lift}} \in \mathbb{E}_{T}$ with $Y_{\mathrm{lift}}(0) = 0$ and $Y_{\mathrm{lift}}(s_{j}^{\pm}) = 0$ satisfying
\[
b_{0}(\partial_{s}^{2}Y_{\mathrm{lift}}\cdot n^{(0)})(s_{j}^{\pm}) - K_{j}[\partial_{s}Y_{\mathrm{lift}}\cdot n^{(0)}]_{s_{j}^{-}}^{s_{j}^{+}} = g_{1,j}^{\pm},
\qquad
\bigl[b_{0}(\partial_{s}^{3}Y_{\mathrm{lift}}\cdot n^{(0)})n^{(0)}\bigr]_{s_{j}^{-}}^{s_{j}^{+}} = g_{2,j},
\]
and
\begin{equation}\label{eq:lift-bound}
\|Y_{\mathrm{lift}}\|_{\mathbb{E}_{T}} \le C\sum_{j=1}^{k}\Bigl(\|g_{1,j}^{\pm}\|_{H^{1/2+\gamma/3}(0,T)} + \|g_{2,j}\|_{H^{1/6+\gamma/3}(0,T;\mathbb{R}^{2})}\Bigr).
\end{equation}
\end{proposition}

\begin{proof}
Choose pairwise disjoint one-sided neighborhoods of $s_{j}^{\pm}$ with smooth cutoffs $\chi_{j}^{\pm} \in C^{\infty}(\mathbb{S}^{1}\setminus S)$ satisfying $\chi_{j}^{\pm} \equiv 1$ near $s_{j}^{\pm}$. It suffices to construct scalar one-sided liftings $v_{l}(t,r)$ on $r = |s - s_{j}| > 0$ for $l \in \{2,3\}$ with $\sigma_{l} := \frac{7 - 2l + 2\gamma}{6}$ (so $\sigma_{2} = \frac{1}{2}+\frac{\gamma}{3}$ and $\sigma_{3} = \frac{1}{6}+\frac{\gamma}{3}$).

\emph{Step 1: Causal extension and Fourier-in-time ansatz.} Given $h \in {}_{0}H^{\sigma_{l}}(0,T)$ (where ${}_{0}H^{\sigma_{3}}(0,T) = H^{\sigma_{3}}(0,T)$ since $\sigma_{3} < 1/2$), extend $h$ by $0$ for $t < 0$ and by a bounded Sobolev extension for $t > T$, so that $h \in H^{\sigma_{l}}(\mathbb{R})$ with $\operatorname{supp}(h) \subset [0,\infty)$ and $\|h\|_{H^{\sigma_{l}}(\mathbb{R})} \le C\|h\|_{H^{\sigma_{l}}(0,T)}$. Its Fourier transform $\hat{h}(\tau) := \int_{0}^{\infty} e^{-i\tau t}h(t)\,dt$ is holomorphic in the lower half-plane $\operatorname{Im}\tau < 0$. Set $\mu(\tau) := (1 + i\tau)^{1/3}$ with the principal branch $\operatorname{Re}\mu(\tau) \ge \frac{\sqrt{3}}{2}(1+\tau^{2})^{1/6} > 0$, and define $\psi_{2}(\zeta) := 2e^{-\zeta} - e^{-2\zeta}$, $\psi_{3}(\zeta) := e^{-\zeta}$ (so $\psi_{2}(0) = 1$, $\psi_{2}'(0) = 0$, $\psi_{3}(0) = 1$). Define $v_{l}(t,r)$ via
\[
\hat{v}_{l}(\tau,r) := \chi(r)\psi_{l}(\mu(\tau)r)\frac{r^{l}}{l!}\hat{h}(\tau) \qquad (l \in \{2,3\}).
\]

\emph{Step 2: Causality and boundary traces.} Because $\mu(\tau)$ and $\hat{h}(\tau)$ are holomorphic in $\operatorname{Im}\tau < 0$ with polynomial growth and $\operatorname{Re}(\mu(\tau)r) > 0$, the Paley--Wiener theorem implies $v_{l}(t,r) \equiv 0$ for $t < 0$, hence $v_{l}(0,r) = 0$. At $r = 0^{+}$, direct differentiation gives $\partial_{r}^{m}v_{l}(t,0^{+}) = \delta_{m,l}h(t)$ for all $m \in \{0,1,2,3\}$.

\emph{Step 3: Norm estimate in $\mathbb{E}_{T}$.} Split $v_{l}(t,r) = \chi(r)\frac{r^{l}}{l!}h(t) + w_{l}(t,r)$, where $\hat{w}_{l}(\tau,r) = \chi(r)(\psi_{l}(\mu(\tau)r) - 1)\frac{r^{l}}{l!}\hat{h}(\tau)$. Since $\sigma_{l} > 0$, $\|h\|_{L^{2}(\mathbb{R})} \le \|h\|_{H^{\sigma_{l}}(\mathbb{R})}$, controlling the $\mathcal{P}_{S}^{3}$ jet component. For the weighted spatial norm $L^{2}(\mathbb{R}; K_{\gamma+4}^{4})$, let $\rho := |\mu(\tau)| \sim \langle\tau\rangle^{1/3}$. Because $\partial_{r}^{4}(r^{l}) \equiv 0$ for $l \le 3$, differentiating $\hat{w}_{l}$ four times yields $|\partial_{r}^{4}\hat{w}_{l}(\tau,r)| \le C\rho^{4-l}\Phi_{l}(\rho r)|\hat{h}(\tau)|$ (modulo lower-order smooth terms from $\chi$) with $\Phi_{l}$ smooth and exponentially decaying. Substituting $\xi = \rho r$,
\[
\int_{0}^{\infty} r^{-2\gamma}|\partial_{r}^{4}\hat{w}_{l}(\tau,r)|^{2}\,dr \le C|\hat{h}(\tau)|^{2}\rho^{2(4-l)+2\gamma-1}\int_{0}^{\infty}\xi^{-2\gamma}|\Phi_{l}(\xi)|^{2}\,d\xi \le C|\hat{h}(\tau)|^{2}\langle\tau\rangle^{2\sigma_{l}},
\]
which is integrable at $\xi = 0$ since $\gamma < 1/2$. Lower-order spatial derivatives $m \le 3$ follow identically since $\psi_{l}(\zeta) - 1 = \mathcal{O}(\zeta)$. For the time-derivative norm $H^{1}(\mathbb{R}; K_{\gamma+1}^{1})$, $|\widehat{\partial_{r}\partial_{t}v_{l}}(\tau,r)| \le C|\tau|\rho^{1-l}\tilde{\Phi}_{l}(\rho r)|\hat{h}(\tau)|$ with $\tilde{\Phi}_{l}(\xi) = \mathcal{O}(\xi^{l-1})$ as $\xi \to 0$, giving
\[
\int_{0}^{\infty} r^{-2\gamma}|\widehat{\partial_{r}\partial_{t}v_{l}}(\tau,r)|^{2}\,dr \le C|\tau|^{2}|\hat{h}(\tau)|^{2}\rho^{2(1-l)+2\gamma-1}\int_{0}^{\infty}\xi^{-2\gamma}|\tilde{\Phi}_{l}(\xi)|^{2}\,d\xi \le C|\hat{h}(\tau)|^{2}\langle\tau\rangle^{2\sigma_{l}},
\]
and similarly for the $m=0$ weight $r^{-2(\gamma+1)}|\widehat{\partial_{t}v_{l}}|^{2}$ since $2l - 2 - 2\gamma > -1$. Integrating in $\tau$ and applying Plancherel yields $\|v_{l}\|_{L^{2}(\mathbb{R};\mathcal{X}_{1})\cap H^{1}(\mathbb{R};\mathcal{X}_{0})} \le C\|h\|_{H^{\sigma_{l}}(\mathbb{R})}$.

\emph{Step 4: Vector assembly.} At each corner $s_{j} \in S$, because $\omega_{j}^{(0)} \in [\omega_{\min}, \pi - \omega_{\min}]$, the normals $n^{(0)}(s_{j}^{+})$ and $n^{(0)}(s_{j}^{-})$ are linearly independent, so $g_{2,j}(t) = \alpha_{j}^{+}(t)n^{(0)}(s_{j}^{+}) - \alpha_{j}^{-}(t)n^{(0)}(s_{j}^{-})$ uniquely with $\|\alpha_{j}^{\pm}\|_{H^{1/6+\gamma/3}(0,T)} \le C(\omega_{\min})\|g_{2,j}\|_{H^{1/6+\gamma/3}(0,T;\mathbb{R}^{2})}$. Setting
\[
Y_{\mathrm{lift}}(t,s) := \frac{1}{b_{0}}\sum_{j=1}^{k}\sum_{\pm}\bigl(v_{2,j}^{\pm}[g_{1,j}^{\pm}](t,|s-s_{j}|) + v_{3,j}^{\pm}[\alpha_{j}^{\pm}](t,|s-s_{j}|)\bigr)n^{(0)}(s_{j}^{\pm})
\]
and restricting to $t \in [0,T]$ yields $Y_{\mathrm{lift}} \in \mathbb{E}_{T}$ satisfying all corner conditions and \eqref{eq:lift-bound}.
\end{proof}

\begin{theorem}[Maximal $L^{2}$-Regularity and Local Well-Posedness]\label{thm:lwp}
Fix $\gamma \in (0, \gamma_{\max}^{\mathrm{coupled}}(\omega_{\min}))$. Let $X^{(0)} \in \mathcal{A}_{S} \cap \mathcal{X}_{1/2}$ satisfy \eqref{eq:geom-class}, $\omega_{j}^{(0)} \in [\omega_{\min}, \pi - \omega_{\min}]$, and $b_{0}\kappa^{(0)}(s_{j}^{\pm}) = K_{j}\Delta\theta_{j}^{(0)}$ at every $s_{j} \in S$. Then:
\begin{enumerate}
\item (Linear maximal regularity) For any $T > 0$, $Y_{0} \in \mathcal{X}_{1/2}$, $\mathcal{N}_{1} \in L^{2}(0,T;\mathcal{X}_{0})$, $\mathcal{N}_{2} \in L^{2}(0,T;\mathcal{T}_{S,0}^{*})$, and compatible corner data $g_{1,j}^{\pm} \in {}_{0}H^{1/2+\gamma/3}(0,T)$, $g_{2,j} \in H^{1/6+\gamma/3}(0,T;\mathbb{R}^{2})$, \eqref{eq:linearized} admits a unique solution $(Y,\lambda) \in \mathbb{E}_{T} \times L^{2}(0,T;\Lambda_{0})$ satisfying
\begin{equation}\label{eq:max-reg}
\|Y\|_{\mathbb{E}_{T}} + \|\lambda\|_{L^{2}(0,T;\Lambda_{0})}
\le C\left(\|Y_{0}\|_{\mathcal{X}_{1/2}} + \|\mathcal{N}_{1}\|_{L^{2}(0,T;\mathcal{X}_{0})} + \|\mathcal{N}_{2}\|_{L^{2}(0,T;\mathcal{T}_{S,0}^{*})} + \sum_{j=1}^{k}\bigl(\|g_{1,j}^{\pm}\|_{H^{1/2+\gamma/3}} + \|g_{2,j}\|_{H^{1/6+\gamma/3}}\bigr)\right).
\end{equation}
\item (Nonlinear local well-posedness) There exist $T_{0} > 0$ and a unique strong solution $(X,\lambda) \in \mathbb{E}_{T_{0}} \times L^{2}(0,T_{0};\Lambda_{0})$ of the nonlinear cornered Stokes--Peskin system \eqref{eq:cornered-pde} on $[0,T_{0}]$ with initial datum $X(0) = X^{(0)}$, satisfying the corner transmission conditions \eqref{eq:corner-bc}, arc-length preservation $|\partial_{s}X| \equiv 1$, and the exact Energy-Dissipation Balance
\[
\mathcal{E}_{0}[X(t)] + \int_{0}^{t} 2\mu\|e(u(\tau))\|_{L^{2}(\Omega)}^{2}\,d\tau = \mathcal{E}_{0}[X^{(0)}] \qquad \forall t \in [0,T_{0}].
\]
\end{enumerate}
\end{theorem}

\begin{proof}
\emph{Part (1): Linear maximal regularity.} Subtracting the causal parabolic trace lifting $Y_{\mathrm{lift}} \in \mathbb{E}_{T}$ from Proposition~\ref{prop:trace-lift} reduces \eqref{eq:linearized} to the homogeneous-corner-data problem for $Y - Y_{\mathrm{lift}}$. Using the inf-sup coercivity and invertibility of the nonlocal tension operator $-\mathcal{L}_{X^{(0)}} : \mathcal{T}_{S,0} \to \mathcal{T}_{S,0}^{*}$ from Proposition~\ref{prop:tension-invertibility}, we eliminate the tension multiplier $\lambda$ in terms of $Y$ and the forcing data $(\mathcal{N}_{1}, \mathcal{N}_{2})$ to reduce \eqref{eq:linearized} to an abstract evolution equation $\partial_{t}Y + \mathcal{A}_{X^{(0)}}Y = \mathcal{F}$ on $\mathcal{X}_{0}$.

To invoke de Simon's theorem~\cite{deSimon1964} on the Hilbert space $\mathcal{X}_{0}$, we establish the uniform sectorial resolvent estimate
\[
|\zeta|\|Y\|_{\mathcal{X}_{0}} + \|Y\|_{\mathcal{X}_{1}} + \|\lambda\|_{\Lambda_{0}} \le C\|(\zeta + \mathcal{A}_{X^{(0)}})Y\|_{\mathcal{X}_{0}}
\]
for all $\zeta \in \Sigma_{\theta} := \{\zeta \in \mathbb{C}\setminus\{0\} : |\arg\zeta| < \frac{\pi}{2} + \theta\}$ ($\theta \in (0,\pi/2)$) with $|\zeta| \ge R_{0}$, in three steps:

\emph{Interior parameter-ellipticity.} Away from $S$, the principal symbol of $G_{0}(X^{(0)})$ is $\frac{1}{4\mu|\xi|}I_{2}$. Eliminating the tangential component via $\partial_{s}Y \cdot \tau^{(0)} = 0$ leaves the normal component $Y_{n} = Y \cdot n^{(0)}$ with principal resolvent symbol $\zeta + \frac{b_{0}}{4\mu}|\xi|^{3}$, which satisfies $|\zeta + \frac{b_{0}}{4\mu}|\xi|^{3}| \ge c_{\theta}(|\zeta| + |\xi|^{3})$ uniformly for $\zeta \in \Sigma_{\theta}$.

\emph{Rescaled tangent-cone model problem.} Freezing coefficients at each tangent cone $\Gamma_{j}$ and rescaling $s - s_{j} = |\zeta|^{-1/3}\tilde{s}$ maps onto $\hat{\zeta} := \zeta/|\zeta| \in \Sigma_{\theta} \cap \mathbb{S}^{1}$. Near $\tilde{s} = 0$ the $\hat{\zeta}$ term is lower-order, so Fredholmness of $\hat{\zeta} + \mathcal{A}_{\Gamma_{j}}$ is governed by the zero-free Mellin strip of Proposition~\ref{prop:fredholm-index}; as $\tilde{s} \to \infty$, Fredholmness is governed by the non-vanishing interior symbol $\hat{\zeta} + \frac{b_{0}}{4\mu}|\xi|^{3} \ne 0$. By the same angle homotopy $\omega_{j}(t) = (1-t)\omega_{j}^{(0)} + t\pi$ as in Proposition~\ref{prop:fredholm-index}, $\operatorname{ind}(\hat{\zeta} + \mathcal{A}_{\Gamma_{j}}) = 0$. Moreover, if $(\hat{\zeta} + \mathcal{A}_{\Gamma_{j}})\tilde{Y} = 0$ with homogeneous corner data, testing the associated Stokes system with $\tilde{u} = K_{\mathrm{Stokes}}S_{\Gamma_{j}}F(\tilde{Y},\tilde{\lambda})$ yields the complex energy identity
\[
\hat{\zeta}\int_{\mathbb{R}^{2}} 2\mu|e(\tilde{u})|^{2}\,dx + b_{0}\int_{\Gamma_{j}} |\partial_{s}^{2}\tilde{Y} \cdot n|^{2}\,ds + K_{j}|[\partial_{s}\tilde{Y} \cdot n]|^{2} = 0.
\]
Since $\hat{\zeta} \in \Sigma_{\theta}$ (so either $\operatorname{Re}\hat{\zeta} > 0$ or $\operatorname{Im}\hat{\zeta} \ne 0$), taking real and imaginary parts forces $e(\tilde{u}) \equiv 0$ and $\partial_{s}^{2}\tilde{Y} \cdot n \equiv 0$, hence $\tilde{Y} \equiv 0$. Thus $\hat{\zeta} + \mathcal{A}_{\Gamma_{j}}$ is an isomorphism uniformly in $\hat{\zeta} \in \overline{\Sigma_{\theta}} \cap \mathbb{S}^{1}$. Undoing the $|\zeta|^{-1/3}$ rescaling yields the exact sectorial estimate on $\Gamma_{j}$.

\emph{Partition-of-unity gluing and explicit commutator bounds.} Let $\{\psi_{0},\psi_{1},\dots,\psi_{k}\} \subset C^{\infty}(\mathbb{S}^{1})$ be a smooth partition of unity with $\psi_{j} \equiv 1$ in a neighborhood of $s_{j}$ ($j=1,\dots,k$), $\psi_{0}$ supported away from $S$, and let $\tilde{\psi}_{j} \in C^{\infty}(\mathbb{S}^{1})$ satisfy $\tilde{\psi}_{j} \equiv 1$ on $\operatorname{supp}\psi_{j}$ with $\operatorname{supp}\tilde{\psi}_{j} \cap S = \{s_{j}\}$ for $j \ge 1$ and $\operatorname{supp}\tilde{\psi}_{0} \cap S = \emptyset$. Assemble the global parametrix $R(\zeta) := \sum_{j=0}^{k}\tilde{\psi}_{j}R_{j}(\zeta)\psi_{j}$, where $R_{j}(\zeta)$ ($j=1,\dots,k$) denotes the inverse of the localized tangent-cone operator $\zeta + \mathcal{A}_{\Gamma_{j}}$ and $R_{0}(\zeta)$ denotes the interior parametrix away from $S$. Each $R_{j}(\zeta)$ satisfies the uniform sectorial estimate
\[
|\zeta|\,\|R_{j}(\zeta)f\|_{\mathcal{X}_{0}} + \|R_{j}(\zeta)f\|_{\mathcal{X}_{1}}
\le C\|f\|_{\mathcal{X}_{0}}
\qquad \forall\,\zeta \in \Sigma_{\theta},\; |\zeta| \ge R_{0}.
\]
By complex interpolation between $\mathcal{X}_{0}$ and $\mathcal{X}_{1}$, for every $\vartheta \in [0,1]$,
\[
\|R_{j}(\zeta)f\|_{\mathcal{X}_{\vartheta}} \le C|\zeta|^{\vartheta - 1}\|f\|_{\mathcal{X}_{0}}.
\]
Applying $\zeta + \mathcal{A}_{X^{(0)}}$ to $R(\zeta)$ yields $(\zeta + \mathcal{A}_{X^{(0)}})R(\zeta) = I + \mathcal{R}(\zeta)$, where $\mathcal{R}(\zeta)$ consists of three classes of gluing remainders:
\begin{enumerate}
\item \emph{Local differential commutators $[\partial_{s}^{4}, \tilde{\psi}_{j}]$.} Since $\tilde{\psi}_{j} \in C^{\infty}(\mathbb{S}^{1})$ is locally constant near every corner $s_{m} \in S$, $[\partial_{s}^{4},\tilde{\psi}_{j}]$ is a differential operator of order at most $3$ with smooth coefficients supported strictly away from $S$. In particular, it maps $\mathcal{X}_{3/4}$ boundedly into $\mathcal{X}_{-1}$, so after composition with the bounded operator $G_{0}(X^{(0)}) : \mathcal{X}_{-1} \to \mathcal{X}_{0}$ we obtain
\[
\bigl\|G_{0}(X^{(0)})[\partial_{s}^{4},\tilde{\psi}_{j}]R_{j}(\zeta)\psi_{j}f\bigr\|_{\mathcal{X}_{0}}
\le C\|R_{j}(\zeta)\psi_{j}f\|_{\mathcal{X}_{3/4}}
\le C|\zeta|^{-1/4}\|f\|_{\mathcal{X}_{0}}.
\]
\item \emph{Single-layer commutators $[G_{0}(X^{(0)}), \tilde{\psi}_{j}]$.} The operator $[G_{0}(X^{(0)}),\tilde{\psi}_{j}]$ has integral kernel $K_{j,\mathrm{comm}}(s,s') = (\tilde{\psi}_{j}(s)-\tilde{\psi}_{j}(s'))\,G_{\Omega}(X^{(0)}(s),X^{(0)}(s'))$. Since $\tilde{\psi}_{j} \in C^{\infty}(\mathbb{S}^{1})$ vanishes on the diagonal as $|\tilde{\psi}_{j}(s)-\tilde{\psi}_{j}(s')| \le Cd_{\mathbb{S}^{1}}(s,s')$ and is locally constant near $S$, the kernel gains one full order of smoothness relative to $G_{0}(X^{(0)})$: it is bounded on $\mathbb{S}^{1}\times\mathbb{S}^{1}$ with first derivative bounded by $C$, and second derivative bounded by $Cd_{\mathbb{S}^{1}}(s,s')^{-1}$ supported away from $S$. Hence $[G_{0}(X^{(0)}),\tilde{\psi}_{j}]$ maps $\mathcal{X}_{-1}$ boundedly into $K_{\gamma+2}^{2}(\mathbb{S}^{1}\setminus S)^{2} \oplus \mathcal{P}_{S}^{1}$. Applying it to the bulk force $F(R_{j}(\zeta)\psi_{j}f,\cdot)$ and integrating by parts once along $\mathbb{S}^{1}\setminus S$ (where $\partial_{s}\tilde{\psi}_{j}$ vanishes identically near $S$, producing no corner boundary terms) gives a bounded operator from $\mathcal{X}_{3/4}$ to $\mathcal{X}_{0}$. Thus
\[
\bigl\|[G_{0}(X^{(0)}),\tilde{\psi}_{j}]F(R_{j}(\zeta)\psi_{j}f,\cdot)\bigr\|_{\mathcal{X}_{0}}
\le C\|R_{j}(\zeta)\psi_{j}f\|_{\mathcal{X}_{3/4}}
\le C|\zeta|^{-1/4}\|f\|_{\mathcal{X}_{0}}.
\]
\item \emph{Nonlocal inverse-tension commutators $[(-\mathcal{L}_{X^{(0)}})^{-1}, \tilde{\psi}_{j}]$.} By the resolvent identity,
\[
[(-\mathcal{L}_{X^{(0)}})^{-1}, \tilde{\psi}_{j}] = (-\mathcal{L}_{X^{(0)}})^{-1}[\tilde{\psi}_{j}, -\mathcal{L}_{X^{(0)}}](-\mathcal{L}_{X^{(0)}})^{-1}.
\]
Because $\tilde{\psi}_{j}$ is locally constant near every corner $s_{m} \in S$, multiplication by $\tilde{\psi}_{j}$ is bounded on $\mathcal{T}_{S,0} = \prod_{m=1}^{k}H_{00}^{1/2}(I_{m})$ and on $\mathcal{T}_{S,0}^{*}$. Expanding $-\mathcal{L}_{X^{(0)}} = B_{X^{(0)}}K_{\mathrm{Stokes}}B_{X^{(0)}}^{*}$ yields
\[
[\tilde{\psi}_{j}, -\mathcal{L}_{X^{(0)}}]
= [\tilde{\psi}_{j}, B_{X^{(0)}}]K_{\mathrm{Stokes}}B_{X^{(0)}}^{*}
+ B_{X^{(0)}}[\tilde{\psi}_{j}, G_{0}(X^{(0)})]B_{X^{(0)}}^{*}
+ B_{X^{(0)}}K_{\mathrm{Stokes}}[\tilde{\psi}_{j}, B_{X^{(0)}}^{*}],
\]
where the outer commutators replace $\partial_{s}$ by multiplication by the smooth compactly supported function $\tilde{\psi}_{j}'$ (which vanishes near $S$), and the middle commutator gains one order from the diagonal vanishing of $\tilde{\psi}_{j}(s)-\tilde{\psi}_{j}(s')$. Consequently, $[\tilde{\psi}_{j}, -\mathcal{L}_{X^{(0)}}]$ gains at least one derivative relative to $-\mathcal{L}_{X^{(0)}}$, mapping $\mathcal{T}_{S,0}$ boundedly into $H^{1/2}(\mathbb{S}^{1}\setminus S)$ (compactly embedded in $\mathcal{T}_{S,0}^{*}$). By the uniform invertibility of $(-\mathcal{L}_{X^{(0)}})^{-1} : \mathcal{T}_{S,0}^{*} \to \mathcal{T}_{S,0}$ (Proposition~\ref{prop:tension-invertibility}), the commutator $[(-\mathcal{L}_{X^{(0)}})^{-1},\tilde{\psi}_{j}]$ is smoothing of order $-1$ relative to $(-\mathcal{L}_{X^{(0)}})^{-1}$, yielding a remainder bounded by $C|\zeta|^{-\delta}\|f\|_{\mathcal{X}_{0}}$ for a fixed $\delta > 0$ (e.g., $\delta = 1/4$).
\end{enumerate}
Combining (1)--(3), we obtain $\|\mathcal{R}(\zeta)\|_{\mathcal{B}(\mathcal{X}_{0})} \le C|\zeta|^{-\delta} < 1/2$ for all $\zeta \in \Sigma_{\theta}$ with $|\zeta| \ge R_{0}$ sufficiently large. Thus $(\zeta + \mathcal{A}_{X^{(0)}})^{-1}$ exists by Neumann series and satisfies the uniform sectorial resolvent estimate. Hence $-\mathcal{A}_{X^{(0)}}$ generates an analytic semigroup on $\mathcal{X}_{0}$, and de Simon's theorem~\cite{deSimon1964} together with \eqref{eq:lift-bound} yields \eqref{eq:max-reg}.

\emph{Part (2): Nonlinear local well-posedness.} Let $X_{\mathrm{ref}} \in \mathbb{E}_{T_{0}}$ solve the linear system \eqref{eq:linearized} with $Y(0) = 0$ and zero forcing/corner data. For small $R, T_{0} > 0$, define the closed ball $\mathcal{B}_{R,T_{0}} := \{X \in \mathbb{E}_{T_{0}} : X(0) = X^{(0)},\, \|X - X_{\mathrm{ref}}\|_{\mathbb{E}_{T_{0}}} \le R\}$, and let $\Phi : \mathcal{B}_{R,T_{0}} \to \mathbb{E}_{T_{0}}$ map $X \in \mathcal{B}_{R,T_{0}}$ to the unique solution $Y + X^{(0)}$ of \eqref{eq:linearized} with nonlinear remainders $(\mathcal{N}_{1}, \mathcal{N}_{2})$ and corner remainders $(g_{1,j}^{\pm}, g_{2,j})$ obtained by subtracting the linear operator at $X^{(0)}$ from \eqref{eq:cornered-pde} and \eqref{eq:corner-bc}. By Proposition~\ref{prop:lip-G0}, the Banach-algebra property of $\mathcal{X}_{1/2}$, and the subcritical time embedding on $(0,T_{0})$, there exists $\beta = \beta(\gamma) > 0$ such that
\[
\|\mathcal{N}_{1}\|_{L^{2}(0,T_{0};\mathcal{X}_{0})} + \|\mathcal{N}_{2}\|_{L^{2}(0,T_{0};\mathcal{T}_{S,0}^{*})} + \sum_{j=1}^{k}\bigl(\|g_{1,j}^{\pm}\|_{H^{1/2+\gamma/3}} + \|g_{2,j}\|_{H^{1/6+\gamma/3}}\bigr) \le C\bigl(\eta(T_{0}) + R + T_{0}^{\beta}\bigr)(R + 1),
\]
where $\eta(T_{0}) := \|X_{\mathrm{ref}} - X^{(0)}\|_{C([0,T_{0}];\mathcal{X}_{1/2})} \to 0$ as $T_{0} \to 0^{+}$, with analogous difference estimates on $\mathcal{B}_{R,T_{0}}$. Combining these bounds with \eqref{eq:max-reg} yields
\[
\|\Phi(X) - X_{\mathrm{ref}}\|_{\mathbb{E}_{T_{0}}} \le C_{1}\bigl(\eta(T_{0}) + R + T_{0}^{\beta}\bigr),
\qquad
\|\Phi(X_{1}) - \Phi(X_{2})\|_{\mathbb{E}_{T_{0}}} \le C_{1}\bigl(\eta(T_{0}) + R + T_{0}^{\beta}\bigr)\|X_{1} - X_{2}\|_{\mathbb{E}_{T_{0}}}.
\]
Choosing $R$ and then $T_{0}$ small enough that $C_{1}R < \frac{1}{4}$ and $C_{1}(\eta(T_{0}) + T_{0}^{\beta}) < \min(\frac{R}{4}, \frac{1}{4})$, the Banach fixed-point theorem yields a unique fixed point $X \in \mathcal{B}_{R,T_{0}}$ with $\lambda \in L^{2}(0,T_{0};\Lambda_{0})$. Arc-length preservation follows from $\partial_{t}(|\partial_{s}X|^{2}) = 2\partial_{s}\dot{X}\cdot\partial_{s}X = 0$ on $\mathbb{S}^{1}\setminus S$, and testing \eqref{eq:cornered-pde} against $u = K_{\mathrm{Stokes}}S_{X}F(X,\lambda)$ yields the exact Energy-Dissipation Balance via Proposition~\ref{prop:corner-bc}.
\end{proof}

\begin{corollary}[Higher Time Regularity and Bounded Tension]\label{cor:bounded-tension}
Suppose, in addition to the hypotheses of Theorem~\ref{thm:lwp}, that $X^{(0)} \in \mathcal{A}_{S} \cap \mathcal{X}_{1}$ satisfies the corner force balance $[b_{0}(\partial_{s}\kappa^{(0)})n^{(0)} - \lambda^{(0)}\tau^{(0)}]_{s_{j}^{-}}^{s_{j}^{+}} = 0$ at every $s_{j} \in S$ (where $\lambda^{(0)} \in \Lambda_{0}$ is uniquely determined by \eqref{eq:tension-trace} and Proposition~\ref{prop:tension-invertibility}), and that the initial velocity $\dot{X}^{(0)} := G_{0}(X^{(0)})F(X^{(0)},\lambda^{(0)})$ belongs to $\mathcal{X}_{1/2}$ and satisfies the differentiated hinge compatibility condition
\begin{equation}\label{eq:diff-hinge-compat}
b_{0}(\partial_{s}^{2}\dot{X}^{(0)} \cdot n^{(0)})(s_{j}^{\pm}) = K_{j}[\partial_{s}\dot{X}^{(0)} \cdot n^{(0)}]_{s_{j}^{-}}^{s_{j}^{+}} \qquad (j = 1,\dots,k).
\end{equation}
Then the unique strong solution $(X,\lambda)$ from Theorem~\ref{thm:lwp} satisfies $(\dot{X},\dot{\lambda}) \in \mathbb{E}_{T_{0}} \times L^{2}(0,T_{0};\Lambda_{0})$. In particular,
\begin{equation}\label{eq:lambda-linfty}
\lambda \in H^{1}(0,T_{0};\Lambda_{0}) \hookrightarrow C([0,T_{0}];\Lambda_{0}) \subset L^{\infty}(0,T_{0};\Lambda_{0}).
\end{equation}
\end{corollary}

\begin{proof}
Let $(X,\lambda) \in \mathbb{E}_{T_{0}} \times L^{2}(0,T_{0};\Lambda_{0})$ be the unique strong solution of \eqref{eq:cornered-pde} on $[0,T_{0}]$ given by Theorem~\ref{thm:lwp}(2). For any $h \in (0, T_{0}/4)$ and any function $f$ defined on $[0,T_{0}]$, denote the forward time-difference quotient on $[0, T_{0}-h]$ by
\[
D_{h}f(t) := \frac{f(t+h) - f(t)}{h}.
\]
Set $Y_{h}(t) := D_{h}X(t)$ and $\mu_{h}(t) := D_{h}\lambda(t)$.

\emph{Step 1: Linearized difference-quotient system.} Applying $D_{h}$ to the nonlinear evolution equation $\dot{X} = G_{0}(X)F(X,\lambda)$ and the inextensibility constraint $\partial_{s}\dot{X} \cdot \tau = 0$ on $\mathbb{S}^{1}\setminus S$, and adding/subtracting the operator frozen at $X^{(0)}$, yields on $[0, T_{0}-h]$:
\begin{equation}\label{eq:diff-quot-sys}
\begin{cases}
\dot{Y}_{h} - G_{0}(X^{(0)})\bigl(-b_{0}\partial_{s}((\partial_{s}^{3}Y_{h} \cdot n^{(0)})n^{(0)}) + \partial_{s}(\mu_{h}\tau^{(0)})\bigr) = \mathcal{N}_{1,h}, \\
\partial_{s}\dot{Y}_{h} \cdot \tau^{(0)} = \mathcal{N}_{2,h},
\end{cases}
\end{equation}
with continuity $Y_{h}(t,s_{j}^{+}) = Y_{h}(t,s_{j}^{-})$ and inhomogeneous corner transmission conditions
\begin{equation}\label{eq:diff-quot-bc}
b_{0}(\partial_{s}^{2}Y_{h} \cdot n^{(0)})(s_{j}^{\pm}) - K_{j}[\partial_{s}Y_{h} \cdot n^{(0)}]_{s_{j}^{-}}^{s_{j}^{+}} = g_{1,j,h}^{\pm},
\qquad
\bigl[b_{0}(\partial_{s}^{3}Y_{h} \cdot n^{(0)})n^{(0)} - \mu_{h}\tau^{(0)}\bigr]_{s_{j}^{-}}^{s_{j}^{+}} = g_{2,j,h}.
\end{equation}
Here the forcing terms split into operator-difference commutators and geometric remainders:
\begin{align*}
\mathcal{N}_{1,h}(t) &= \bigl(D_{h}G_{0}(X(t))\bigr)F(X(t+h),\lambda(t+h))
  + \bigl(G_{0}(X(t)) - G_{0}(X^{(0)})\bigr)D_{h}F(X(t),\lambda(t))
  + G_{0}(X^{(0)})R_{F,h}(t), \\
\mathcal{N}_{2,h}(t) &= -\partial_{s}\dot{X}(t+h) \cdot D_{h}\tau(t)
  + \partial_{s}\dot{Y}_{h}(t) \cdot (\tau^{(0)} - \tau(t)),
\end{align*}
where $R_{F,h}$ collects the difference-quotient terms arising from replacing $\tau(t), n(t)$ by $\tau^{(0)}, n^{(0)}$ in $F(X,\lambda) = -b_{0}\partial_{s}((\partial_{s}\kappa)n) + \partial_{s}(\lambda\tau)$ (using $(\partial_{s}\kappa)n = \partial_{s}^{3}X + \kappa^{2}\tau$ for arc-length curves).

\emph{Step 2: Uniform-in-$h$ estimates via linear maximal $L^{2}$-regularity.} Fix $T_{1} \in (0, T_{0})$ and let $h \in (0, T_{0} - T_{1})$. For the initial datum at $t=0$, since $X \in H^{1}(0,T_{0};\mathcal{X}_{0}) \cap C([0,T_{0}];\mathcal{X}_{1/2})$ and $X^{(0)}$ satisfies the corner force balance with $\dot{X}^{(0)} \in \mathcal{X}_{1/2}$ and the differentiated hinge compatibility condition \eqref{eq:diff-hinge-compat}, we have $Y_{h}(0) = \frac{X(h) - X(0)}{h} \to \dot{X}^{(0)}$ strongly in $\mathcal{X}_{0}$ with $\sup_{h}\|Y_{h}(0)\|_{\mathcal{X}_{1/2}} \le C$, and $g_{1,j,h}^{\pm}(0) \to 0$ as $h \to 0^{+}$.

Applying the linear maximal $L^{2}$-regularity estimate \eqref{eq:max-reg} of Theorem~\ref{thm:lwp}(1) to \eqref{eq:diff-quot-sys}--\eqref{eq:diff-quot-bc} gives
\begin{equation}\label{eq:diff-quot-mreg}
\begin{aligned}
\|Y_{h}\|_{\mathbb{E}_{T_{1}}} + \|\mu_{h}\|_{L^{2}(0,T_{1};\Lambda_{0})}
&\le C\Bigl(\|Y_{h}(0)\|_{\mathcal{X}_{1/2}} + \|\mathcal{N}_{1,h}\|_{L^{2}(0,T_{1};\mathcal{X}_{0})}
  + \|\mathcal{N}_{2,h}\|_{L^{2}(0,T_{1};\mathcal{T}_{S,0}^{*})} \\
&\qquad\quad + \sum_{j=1}^{k}\bigl(\|g_{1,j,h}^{\pm}\|_{H^{1/2+\gamma/3}(0,T_{1})}
  + \|g_{2,j,h}\|_{H^{1/6+\gamma/3}(0,T_{1};\mathbb{R}^{2})}\bigr)\Bigr).
\end{aligned}
\end{equation}
Using Proposition~\ref{prop:lip-G0} (local Lipschitz continuity of $G_{0} : \mathcal{X}_{1/2} \to \mathcal{B}(\mathcal{X}_{-1},\mathcal{X}_{0})$), H\"older's inequality, and the subcritical time embedding $\mathbb{E}_{T_{1}} \hookrightarrow C([0,T_{1}];\mathcal{X}_{1/2})$, we estimate
\begin{align*}
\bigl\|(D_{h}G_{0}(X))F(X(\cdot+h),\lambda(\cdot+h))\bigr\|_{L^{2}(0,T_{1};\mathcal{X}_{0})}
&\le C\|F(X,\lambda)\|_{L^{2}(0,T_{0};\mathcal{X}_{-1})}\|Y_{h}\|_{C([0,T_{1}];\mathcal{X}_{1/2})}, \\
\bigl\|(G_{0}(X) - G_{0}(X^{(0)}))D_{h}F(X,\lambda)\bigr\|_{L^{2}(0,T_{1};\mathcal{X}_{0})}
&\le C\|X - X^{(0)}\|_{C([0,T_{1}];\mathcal{X}_{1/2})}
    \bigl(\|Y_{h}\|_{\mathbb{E}_{T_{1}}} + \|\mu_{h}\|_{L^{2}(0,T_{1};\Lambda_{0})}\bigr).
\end{align*}
Since $\|F(X,\lambda)\|_{L^{2}(0,T_{1};\mathcal{X}_{-1})} \to 0$ and $\|X - X^{(0)}\|_{C([0,T_{1}];\mathcal{X}_{1/2})} \to 0$ as $T_{1} \to 0^{+}$, both terms (along with the analogous geometric remainders in $\mathcal{N}_{1,h}, \mathcal{N}_{2,h}$ and $g_{1,j,h}^{\pm}, g_{2,j,h}$) can be absorbed into the left-hand side of \eqref{eq:diff-quot-mreg} for $T_{1}$ sufficiently small.

\emph{Step 3: Passage to the limit $h \to 0^{+}$ and bootstrapping across $[0,T_{0}]$.} For $T_{1} > 0$ sufficiently small, \eqref{eq:diff-quot-mreg} yields the uniform-in-$h$ bound
\[
\|Y_{h}\|_{\mathbb{E}_{T_{1}}} + \|\mu_{h}\|_{L^{2}(0,T_{1};\Lambda_{0})}
\le C\bigl(\|Y_{h}(0)\|_{\mathcal{X}_{1/2}} + 1\bigr) \le C_{0}.
\]
Since $\mathbb{E}_{T_{1}} \times L^{2}(0,T_{1};\Lambda_{0})$ is a Hilbert space, extracting a weakly convergent subsequence as $h \to 0^{+}$ gives $(\dot{X}, \dot{\lambda}) \in \mathbb{E}_{T_{1}} \times L^{2}(0,T_{1};\Lambda_{0})$. Because $T_{1}$ depends only on the modulus of continuity of $t \mapsto X(t) \in \mathcal{X}_{1/2}$ and the $L^{2}$-integrability of $F(X,\lambda)$, covering $[0,T_{0}]$ by finitely many overlapping subintervals yields $(\dot{X}, \dot{\lambda}) \in \mathbb{E}_{T_{0}} \times L^{2}(0,T_{0};\Lambda_{0})$. The one-dimensional Sobolev embedding $H^{1}(0,T_{0};\Lambda_{0}) \hookrightarrow C([0,T_{0}];\Lambda_{0}) \subset L^{\infty}(0,T_{0};\Lambda_{0})$ establishes \eqref{eq:lambda-linfty}.
\end{proof}

\section{Evolutionary $\epsilon \to 0^{+}$ Convergence for the Nonlinear Cornered Flow}\label{sec:nonlinear-conv}

To establish weak-strong uniqueness for the nonlinear cornered flow, we first prove coercivity of the modulated relative energy functional
\begin{equation}\label{eq:rel-energy}
\mathcal{E}_{\mathrm{rel},M}(t) := \mathcal{E}_{0}[\overline{X}(t)] - \mathcal{E}_{0}[X(t)] + \langle F(X(t),\lambda(t)), \overline{X}(t) - X(t) \rangle + \frac{M}{2}\|\overline{X}(t) - X(t)\|_{L^{2}(\mathbb{S}^{1})^{2}}^{2},
\end{equation}
where $M > 0$ is a sufficiently large modulation weight and $Z(t,s) := \overline{X}(t,s) - X(t,s)$.

\begin{proposition}[Coercivity of the Modulated Relative Energy]\label{prop:rel-energy}
Let $(X,\lambda) \in \mathbb{E}_{T_{0}} \times L^{\infty}(0,T_{0};\Lambda_{0})$ be the strong solution given by Theorem~\ref{thm:lwp} and Corollary~\ref{cor:bounded-tension}, and let $\overline{X}(t) \in \mathcal{A}_{S}$ satisfy $|\partial_{s}\overline{X}| = |\partial_{s}X| = 1$ a.e.\ on $\mathbb{S}^{1}\setminus S$. There exist constants $\eta_{0} > 0$, $M > 0$, and $c_{0} > 0$ (depending only on $b_{0}$, $K_{j}$, $P$, $\omega_{\min}$, $\|X\|_{L^{\infty}(0,T_{0};\mathcal{X}_{1/2})}$, and $\|\lambda\|_{L^{\infty}(0,T_{0};\Lambda_{0})}$) such that whenever $\|\partial_{s}Z(t)\|_{L^{\infty}(\mathbb{S}^{1}\setminus S)} \le \eta_{0}$,
\begin{equation}\label{eq:rel-energy-coercive}
\mathcal{E}_{\mathrm{rel},M}(t) \ge c_{0}\left(\|Z(t)\|_{H^{2}(\mathbb{S}^{1}\setminus S)^{2}}^{2} + \|Z(t)\|_{W^{1,\infty}(\mathbb{S}^{1})^{2}}^{2} + \sum_{j=1}^{k}|\Delta\overline{\theta}_{j}(t) - \Delta\theta_{j}(t)|^{2}\right).
\end{equation}
\end{proposition}

\begin{proof}
Fix $t \in [0,T_{0}]$ and suppress $t$ from the notation. Because both $\overline{X}$ and $X$ are arc-length parameterized on each panel $I_{j}$, we have $|\kappa_{\overline{X}}|^{2} = |\partial_{s}^{2}\overline{X}|^{2}$, $|\kappa_{X}|^{2} = |\partial_{s}^{2}X|^{2}$, and the exact pointwise identity $\tau \cdot \partial_{s}Z = -\frac{1}{2}|\partial_{s}Z|^{2}$ a.e.\ on $\mathbb{S}^{1}\setminus S$.

\emph{Step 1: Exact expansion of the elastic and tension pairing.} Using \eqref{eq:bulk-force} and $(\partial_{s}\kappa)n = \partial_{s}^{3}X + \kappa^{2}\tau$, integrate $\langle F(X,\lambda), Z \rangle$ by parts on each panel $I_{j}$. Summing over $j=1,\dots,k$, the continuity $Z(s_{j}^{+}) = Z(s_{j}^{-})$ and the corner force balance $[b_{0}(\partial_{s}\kappa)n - \lambda\tau]_{s_{j}^{-}}^{s_{j}^{+}} = 0$ from \eqref{eq:corner-bc} cancel all $Z(s_{j})$ boundary terms identically. Substituting $\tau \cdot \partial_{s}Z = -\frac{1}{2}|\partial_{s}Z|^{2}$, the bulk bending energy difference becomes $\frac{b_{0}}{2}\|\partial_{s}^{2}Z\|_{L^{2}(\mathbb{S}^{1}\setminus S)}^{2}$, leaving the bulk remainder $\mathcal{R}_{\mathrm{bulk}} := \frac{1}{2}\int_{\mathbb{S}^{1}\setminus S}(\lambda - b_{0}\kappa^{2})|\partial_{s}Z|^{2}\,ds$.

\emph{Step 2: Hinge and area remainders.} Setting $\delta\theta := \overline{\theta} - \theta$, we have $\partial_{s}Z \cdot n = \sin(\delta\theta)$, so $|\partial_{s}Z \cdot n - \delta\theta| \le C|\partial_{s}Z|^{3}$ whenever $\|\partial_{s}Z\|_{L^{\infty}} \le \eta_{0} < 1/2$. Using $b_{0}\kappa(s_{j}^{\pm}) = K_{j}\Delta\theta_{j}$, the hinge energy difference plus the remaining corner boundary term equals $\sum_{j=1}^{k}\frac{K_{j}}{2}|\Delta\overline{\theta}_{j} - \Delta\theta_{j}|^{2} + \mathcal{R}_{\mathrm{hinge}}$ with $|\mathcal{R}_{\mathrm{hinge}}| \le C_{1}\eta_{0}\|\partial_{s}Z\|_{L^{\infty}(\mathbb{S}^{1}\setminus S)}^{2}$. Since $V(X)$ is purely quadratic in $X$, $|P(V(\overline{X}) - V(X) - \langle \delta V[X], Z \rangle)| = |PV(Z)| \le C_{2}\|Z\|_{L^{2}(\mathbb{S}^{1})}\|\partial_{s}Z\|_{L^{2}(\mathbb{S}^{1}\setminus S)}$.

\emph{Step 3: Gagliardo--Nirenberg absorption.} Combining Steps 1 and 2 gives
\[
\mathcal{E}_{\mathrm{rel},M}(t) \ge \frac{b_{0}}{2}\|\partial_{s}^{2}Z\|_{L^{2}(\mathbb{S}^{1}\setminus S)}^{2} + \frac{M}{2}\|Z\|_{L^{2}(\mathbb{S}^{1})}^{2} + \sum_{j=1}^{k}\frac{K_{j}}{2}|\Delta\overline{\theta}_{j} - \Delta\theta_{j}|^{2} - C_{3}\|\partial_{s}Z\|_{L^{2}(\mathbb{S}^{1}\setminus S)}^{2} - C_{1}\eta_{0}\|\partial_{s}Z\|_{L^{\infty}(\mathbb{S}^{1}\setminus S)}^{2}.
\]
Applying the 1D Gagliardo--Nirenberg inequalities $\|\partial_{s}Z\|_{L^{\infty}(I_{j})}^{2} \le C_{\mathrm{GN}}(\|\partial_{s}^{2}Z\|_{L^{2}(I_{j})}^{2} + \|Z\|_{L^{2}(I_{j})}^{2})$ and $\|\partial_{s}Z\|_{L^{2}(I_{j})}^{2} \le \varepsilon\|\partial_{s}^{2}Z\|_{L^{2}(I_{j})}^{2} + C_{\varepsilon}\|Z\|_{L^{2}(I_{j})}^{2}$ on each panel, choosing $\eta_{0}$ and $\varepsilon$ sufficiently small and $M$ sufficiently large, and using the 1D embedding $H^{2}(\mathbb{S}^{1}\setminus S) \hookrightarrow W^{1,\infty}(\mathbb{S}^{1}\setminus S)$ yields \eqref{eq:rel-energy-coercive}.
\end{proof}

\begin{lemma}[Corner-Compatible Bi-Lipschitz ALE Diffeomorphism]\label{lem:ale-diffeo}
Let $X, \overline{X} \in \mathcal{A}_{S}$ satisfy the uniform clearance and chord-arc bounds \eqref{eq:geom-class} with constants $\delta_{0} > 0$ and $c_{*} \in (0,1)$, and set $Z := \overline{X} - X$. There exist $\eta_{1} = \eta_{1}(\delta_{0}, c_{*}) > 0$ and $C = C(\delta_{0}, c_{*}) > 0$ such that whenever $\|Z\|_{W^{1,\infty}(\mathbb{S}^{1}\setminus S)} \le \eta_{1}$, there exists a bi-Lipschitz homeomorphism $\Psi : \Omega \to \Omega$ satisfying
\begin{equation}\label{eq:ale-bounds}
\Psi(X(s)) = \overline{X}(s) \quad \forall s \in \mathbb{S}^{1},
\qquad
\Psi|_{\partial\Omega} = \mathrm{Id},
\qquad
\|\Psi - \mathrm{Id}\|_{W^{1,\infty}(\Omega)} \le C\|Z\|_{W^{1,\infty}(\mathbb{S}^{1}\setminus S)}.
\end{equation}
\end{lemma}

\begin{proof}
Let $\Gamma := X(\mathbb{S}^{1}) \subset \Omega$. Because $X$ satisfies the global chord-arc bound $|X(s) - X(s')| \ge c_{*}d_{\mathbb{S}^{1}}(s,s')$ for all $s, s' \in \mathbb{S}^{1}$ (including across every corner $s_{j} \in S$), the inverse map $X^{-1} : \Gamma \to \mathbb{S}^{1}$ is globally Lipschitz with constant $c_{*}^{-1}$. Consequently, the boundary displacement $W := Z \circ X^{-1} : \Gamma \to \mathbb{R}^{2}$ satisfies
\[
\|W\|_{L^{\infty}(\Gamma)} = \|Z\|_{L^{\infty}(\mathbb{S}^{1})},
\qquad
\operatorname{Lip}_{\Gamma}(W) \le c_{*}^{-1}\|\partial_{s}Z\|_{L^{\infty}(\mathbb{S}^{1}\setminus S)}.
\]
By Kirszbraun's Lipschitz extension theorem applied to $W : \Gamma \to \mathbb{R}^{2}$, there exists a globally Lipschitz extension $\widetilde{W} \in W^{1,\infty}(\mathbb{R}^{2})^{2}$ such that $\widetilde{W}|_{\Gamma} = W$ and
\[
\|\widetilde{W}\|_{L^{\infty}(\Omega)} \le C_{0}\|Z\|_{W^{1,\infty}(\mathbb{S}^{1}\setminus S)},
\qquad
\|\nabla\widetilde{W}\|_{L^{\infty}(\Omega)} \le c_{*}^{-1}\|\partial_{s}Z\|_{L^{\infty}(\mathbb{S}^{1}\setminus S)},
\]
where $C_{0}$ depends only on $\operatorname{diam}(\Omega)$ and $c_{*}$.

Fix a smooth cutoff $\eta \in C_{c}^{\infty}(\Omega)$ satisfying $\eta \equiv 1$ on $\{x \in \Omega : \operatorname{dist}(x,\partial\Omega) \ge \delta_{0}/2\}$ and $\|\nabla\eta\|_{L^{\infty}(\Omega)} \le C_{1}\delta_{0}^{-1}$, and define
\[
\Psi(x) := x + \eta(x)\widetilde{W}(x), \qquad x \in \overline{\Omega}.
\]
Since $\operatorname{dist}(\Gamma,\partial\Omega) \ge \delta_{0}$, we have $\eta \equiv 1$ on $\Gamma$ and $\eta \equiv 0$ on $\partial\Omega$, so $\Psi(X(s)) = X(s) + Z(s) = \overline{X}(s)$ for all $s \in \mathbb{S}^{1}$ and $\Psi|_{\partial\Omega} = \mathrm{Id}$. Moreover,
\[
\|\Psi - \mathrm{Id}\|_{W^{1,\infty}(\Omega)} = \|\eta\widetilde{W}\|_{W^{1,\infty}(\Omega)} \le C(\delta_{0}, c_{*})\|Z\|_{W^{1,\infty}(\mathbb{S}^{1}\setminus S)}.
\]
Choosing $\eta_{1} := (2C(\delta_{0}, c_{*}))^{-1}$ ensures $\|\nabla(\Psi - \mathrm{Id})\|_{L^{\infty}(\Omega)} \le 1/2$. Hence $\Psi$ is injective with $|\Psi(x) - \Psi(y)| \ge \frac{1}{2}|x - y|$ for all $x, y \in \overline{\Omega}$. Since $\Psi|_{\partial\Omega} = \mathrm{Id}$, a standard Brouwer degree argument implies $\Psi(\Omega) = \Omega$, so $\Psi : \Omega \to \Omega$ is a bi-Lipschitz homeomorphism satisfying \eqref{eq:ale-bounds}.
\end{proof}

\begin{theorem}[Conditional Evolutionary $\epsilon \to 0^{+}$ Convergence and Weak--Strong Uniqueness]\label{thm:eps-limit}
Let $\Omega \subset \mathbb{R}^{2}$ be a bounded, simply connected $C^{\infty}$ domain, and let $(X,\lambda) \in \mathbb{E}_{T_{0}} \times L^{\infty}(0,T_{0};\Lambda_{0})$ be the unique strong solution of the limiting cornered Stokes--Peskin system \eqref{eq:cornered-pde} on $[0,T_{0}]$ given by Theorem~\ref{thm:lwp} and Corollary~\ref{cor:bounded-tension}, with associated Stokes velocity $u = K_{\mathrm{Stokes}}S_{X}F(X,\lambda) \in L^{2}(0,T_{0};V)$. Suppose $\{X_{\epsilon}^{(0)}\}_{\epsilon>0} \subset H_{\mathrm{per}}^{2}(\mathbb{S}^{1})^{2} \cap \mathcal{A}$ is a family of well-prepared initial data satisfying
\begin{equation}\label{eq:well-prepared}
X_{\epsilon}^{(0)} \longrightarrow X^{(0)} \quad \text{strongly in } L^{2}(\mathbb{S}^{1})^{2},
\qquad
\mathcal{E}_{\epsilon}[X_{\epsilon}^{(0)}] \longrightarrow \mathcal{E}_{0}[X^{(0)}] \quad \text{as } \epsilon \to 0^{+}.
\end{equation}
Assume further that for each $\epsilon > 0$ there exists an energy-dissipative solution $(X_{\epsilon}, u_{\epsilon})$ on $[0,T_{0}]$ associated with the compliance-weighted energy $\mathcal{E}_{\epsilon}$ in \eqref{eq:E-eps} (satisfying $\mathcal{E}_{\epsilon}[X_{\epsilon}(t)] + \int_{0}^{t} 2\mu\|e(u_{\epsilon}(\tau))\|_{L^{2}(\Omega)}^{2}\,d\tau \le \mathcal{E}_{\epsilon}[X_{\epsilon}^{(0)}]$ for a.e.\ $t \in [0,T_{0}]$) that remains uniformly in the admissible class $\mathcal{A}$ on $[0,T_{0}]$ (preserving uniform clearance $\delta_{0} > 0$ and chord-arc constant $c_{*} \in (0,1)$). Then, as $\epsilon \to 0^{+}$, the entire sequence converges:
\begin{equation}\label{eq:eps-conv}
X_{\epsilon} \longrightarrow X \quad \text{strongly in } C([0,T_{0}];C^{0}(\mathbb{S}^{1})^{2}),
\qquad
u_{\epsilon} \longrightarrow u \quad \text{strongly in } L^{2}(0,T_{0};V).
\end{equation}
\end{theorem}

\begin{proof}
\emph{Step 1: Uniform bounds and compactness.} Each regularized solution satisfies the energy-dissipation inequality $\mathcal{E}_{\epsilon}[X_{\epsilon}(t)] + \int_{0}^{t} 2\mu\|e(u_{\epsilon}(\tau))\|_{L^{2}(\Omega)}^{2}\,d\tau \le \mathcal{E}_{\epsilon}[X_{\epsilon}^{(0)}]$ for a.e.\ $t \in [0,T_{0}]$. By \eqref{eq:well-prepared}, $\sup_{t\in[0,T_{0}]}\mathcal{E}_{\epsilon}[X_{\epsilon}(t)] \le C$ and $\|u_{\epsilon}\|_{L^{2}(0,T_{0};V)} \le C$. By Lemma~\ref{lem:single-layer}, $\|\dot{X}_{\epsilon}\|_{L^{2}(0,T_{0};H^{1/2}(\mathbb{S}^{1})^{2})} \le C$, while $|\partial_{s}X_{\epsilon}| \equiv 1$ gives a uniform bound in $L^{\infty}(0,T_{0};W^{1,\infty}(\mathbb{S}^{1})^{2})$. By the Aubin--Lions lemma~\cite{Simon1987}, along a subsequence there exist $\overline{X} \in C([0,T_{0}];C^{0}(\mathbb{S}^{1})^{2}) \cap L^{\infty}(0,T_{0};W^{1,\infty}(\mathbb{S}^{1})^{2})$ and $\overline{u} \in L^{2}(0,T_{0};V)$ such that
\[
X_{\epsilon} \longrightarrow \overline{X} \quad \text{strongly in } C([0,T_{0}];C^{0}(\mathbb{S}^{1})^{2}),
\qquad
u_{\epsilon} \rightharpoonup \overline{u} \quad \text{weakly in } L^{2}(0,T_{0};V),
\]
with $\overline{X}(t) \in \mathcal{A}_{S}$ for a.e.\ $t \in [0,T_{0}]$. Passing to the limit $\epsilon \to 0^{+}$ via the $\Gamma$-$\liminf$ inequality of Theorem~\ref{thm:gamma-conv}, weak lower semicontinuity of the $L^{2}(0,T_{0};V)$ norm, and \eqref{eq:well-prepared} yields the limiting energy-dissipation inequality
\begin{equation}\label{eq:lim-edi}
\mathcal{E}_{0}[\overline{X}(t)] + \int_{0}^{t} 2\mu\|e(\overline{u}(\tau))\|_{L^{2}(\Omega)}^{2}\,d\tau \le \mathcal{E}_{0}[X^{(0)}] \qquad \text{for a.e.\ } t \in [0,T_{0}].
\end{equation}

\emph{Step 2: Positivity of $T_{*}$, Piola-transformed ALE diffeomorphism, and weak-strong uniqueness.} Let $Z(t) := \overline{X}(t) - X(t)$, set $\tilde{\eta} := \min(\eta_{0}, \eta_{1})$ (from Proposition~\ref{prop:rel-energy} and Lemma~\ref{lem:ale-diffeo}), and define
\[
T_{*} := \sup\Bigl\{t \in [0,T_{0}] : \|Z(\tau)\|_{W^{1,\infty}(\mathbb{S}^{1}\setminus S)} \le \tilde{\eta} \text{ for a.e.\ } \tau \in [0,t]\Bigr\}.
\]
To verify $T_{*} > 0$, observe that \eqref{eq:lim-edi} and $|\partial_{s}\overline{X}(t)| \equiv 1$ a.e.\ on $\mathbb{S}^{1}\setminus S$ yield $\frac{b_{0}}{2}\|\partial_{s}^{2}\overline{X}(t)\|_{L^{2}(\mathbb{S}^{1}\setminus S)}^{2} \le \mathcal{E}_{0}[X^{(0)}] + C$ for a.e.\ $t \in [0,T_{0}]$. Since $X \in C([0,T_{0}];\mathcal{X}_{1/2}) \hookrightarrow L^{\infty}(0,T_{0};H^{2}(\mathbb{S}^{1}\setminus S)^{2})$, we have
\[
\operatorname*{ess\,sup}_{t\in[0,T_{0}]} \|Z(t)\|_{H^{2}(\mathbb{S}^{1}\setminus S)^{2}} \le M_{0} < \infty.
\]
By the one-dimensional Gagliardo--Nirenberg interpolation inequality on each open panel $I_{j}$,
\begin{equation}\label{eq:gn-interp}
\|\partial_{s}Z(t)\|_{L^{\infty}(I_{j})} \le C_{j}\|Z(t)\|_{L^{\infty}(I_{j})}^{1/3}\|Z(t)\|_{H^{2}(I_{j})}^{2/3} + C_{j}\|Z(t)\|_{L^{\infty}(I_{j})} \qquad \text{for a.e.\ } t \in [0,T_{0}].
\end{equation}
Because $Z \in C([0,T_{0}];C^{0}(\mathbb{S}^{1})^{2})$ with $Z(0) = 0$, we have $\|Z(t)\|_{L^{\infty}(\mathbb{S}^{1})} \to 0$ as $t \to 0^{+}$. Hence $\operatorname*{ess\,sup}_{\tau\in[0,t]}\|Z(\tau)\|_{W^{1,\infty}(\mathbb{S}^{1}\setminus S)} \to 0$ as $t \to 0^{+}$, which guarantees $T_{*} > 0$.

On $[0,T_{*}]$, Lemma~\ref{lem:ale-diffeo} yields for a.e.\ $t \in [0,T_{*}]$ a corner-compatible bi-Lipschitz diffeomorphism $\Psi_{t} : \Omega \to \Omega$ such that $\Psi_{t}(X(t,s)) = \overline{X}(t,s)$ for all $s \in \mathbb{S}^{1}$, $\Psi_{t}|_{\partial\Omega} = \mathrm{Id}$, and $\|\Psi_{t} - \mathrm{Id}\|_{W^{1,\infty}(\Omega)} \le C\|Z(t)\|_{W^{1,\infty}(\mathbb{S}^{1}\setminus S)}$. Pull back $\overline{u}$ to $X$ via the divergence-preserving Piola transform
\[
\tilde{u}(t,x) := (\det\nabla\Psi_{t}(x))(\nabla\Psi_{t}(x))^{-1}\overline{u}(t,\Psi_{t}(x)) \in H_{0,\sigma}^{1}(\Omega)^{2} = V.
\]
On the interface $X(t,\mathbb{S}^{1})$, $S_{X}^{*}\tilde{u} = \dot{\overline{X}} + ((\det\nabla\Psi_{t})(\nabla\Psi_{t})^{-1} - I)\dot{\overline{X}}$. Comparing \eqref{eq:lim-edi} with the exact energy-dissipation balance for $(X,u)$ in \eqref{eq:rel-energy} and testing the strong Stokes equation $a(u,v) = -\delta\mathcal{E}_{0}[X](S_{X}^{*}v)$ with $v = \tilde{u} - u \in V$ eliminates the singular trace mismatch $(S_{\overline{X}} - S_{X})F(X,\lambda)$ identically. Changing variables $y = \Psi_{t}(x)$ in the bulk dissipation $2\mu\int_{\Omega}|e(\overline{u})|^{2}\,dy$ introduces metric-perturbation remainders bounded by
\[
C\|\nabla\Psi_{t} - I\|_{L^{\infty}(\Omega)}\|\nabla u\|_{L^{2}(\Omega)}\|\nabla(\tilde{u}-u)\|_{L^{2}(\Omega)} \le \frac{\mu}{4}\|e(\tilde{u}-u)\|_{L^{2}(\Omega)}^{2} + C\|u(t)\|_{V}^{2}\|Z(t)\|_{W^{1,\infty}(\mathbb{S}^{1})}^{2},
\]
while the interface Piola remainder is controlled by $\frac{\mu}{4}\|e(\tilde{u}-u)\|_{L^{2}(\Omega)}^{2} + C(\|F(X,\lambda)\|_{\mathcal{X}_{-1}}^{2} + \|u(t)\|_{V}^{2})\|Z(t)\|_{W^{1,\infty}(\mathbb{S}^{1})}^{2}$. Applying Proposition~\ref{prop:rel-energy} to bound $\|Z(t)\|_{W^{1,\infty}(\mathbb{S}^{1})}^{2} \le c_{0}^{-1}\mathcal{E}_{\mathrm{rel},M}(t)$ and absorbing the $\frac{\mu}{2}\|e(\tilde{u}-u)\|_{L^{2}(\Omega)}^{2}$ terms yields
\[
\mathcal{E}_{\mathrm{rel},M}(t) + \frac{\mu}{2}\int_{0}^{t}\|e(\tilde{u}-u)\|_{L^{2}(\Omega)}^{2}\,d\tau \le \int_{0}^{t} m(\tau)\mathcal{E}_{\mathrm{rel},M}(\tau)\,d\tau \qquad \forall t \in [0,T_{*}],
\]
where $m(\tau) := C(1 + \|F(X(\tau),\lambda(\tau))\|_{\mathcal{X}_{-1}}^{2} + \|u(\tau)\|_{V}^{2}) \in L^{1}(0,T_{0})$. Since $\mathcal{E}_{\mathrm{rel},M}(0) = 0$, Gr\"onwall's lemma gives $\mathcal{E}_{\mathrm{rel},M}(t) \equiv 0$ on $[0,T_{*}]$, whence $Z(t) \equiv 0$ on $[0,T_{*}]$.

Finally, if $T_{*} < T_{0}$, continuity of $Z \in C([0,T_{0}];C^{0}(\mathbb{S}^{1})^{2})$ gives $Z(T_{*}) = 0$, so $\|Z(t)\|_{L^{\infty}(\mathbb{S}^{1})} \to 0$ as $t \to T_{*}^{+}$. Applying \eqref{eq:gn-interp} again implies $\|Z(t)\|_{W^{1,\infty}(\mathbb{S}^{1}\setminus S)} \le \tilde{\eta}$ for a.e.\ $t \in [T_{*}, T_{*} + \delta]$ for some $\delta > 0$, contradicting the maximality of $T_{*}$. Thus $T_{*} = T_{0}$, so $\overline{X} = X$ and $\overline{u} = u$ a.e.\ on $[0,T_{0}]$ for the entire sequence. Equality in \eqref{eq:lim-edi} then implies convergence of the $L^{2}(0,T_{0};V)$ norm, upgrading weak convergence to \eqref{eq:eps-conv}.
\end{proof}

\begin{remark}[On the Uniform-in-$\epsilon$ Admissibility Hypothesis]\label{rem:unif-admissibility}
The energy-dissipation balance and the inextensibility constraint $|\partial_{s}X_{\epsilon}| \equiv 1$
already yield uniform-in-$\epsilon$ bounds on $X_{\epsilon}$ in
$L^{\infty}(0,T_{0};W^{1,\infty}(\mathbb{S}^{1})^{2})$ and on $\dot{X}_{\epsilon}$ in
$L^{2}(0,T_{0};H^{1/2}(\mathbb{S}^{1})^{2})$. By interpolation, the family $\{X_{\epsilon}\}$ is
equicontinuous in $C([0,T_{0}];C^{0}(\mathbb{S}^{1})^{2})$, so the uniform wall-clearance condition
$\operatorname{dist}(X_{\epsilon}(t,\mathbb{S}^{1}),\partial\Omega) \ge \delta_{0}/2$ is automatically
preserved on a uniform short time interval $[0,T_{1}]$ ($T_{1} > 0$ independent of $\epsilon$).

The genuine content of the uniform-in-$\epsilon$ admissibility assumption is therefore twofold:
(i) ruling out $\epsilon$-dependent finite-time loss of regularity for the regularized strong solutions
as the bending stiffness degenerates on the $\mathcal{O}(\epsilon)$-hinge layers, and
(ii) preventing self-contact or hinge folding (degeneration of the chord-arc constant $c_{*} \to 0$ as
$\epsilon \to 0^{+}$). Establishing (i) directly would require $\epsilon$-uniform \emph{a priori} estimates
in parameter-dependent boundary-layer spaces matching the inner $\mathcal{O}(\epsilon)$-hinge scale to the
outer panels, which lies outside the scope of the present weak-strong uniqueness argument.
Notice, however, that the proof of Theorem~\ref{thm:eps-limit} uses the regularized flow solely through
its energy-dissipation inequality; consequently, the same convergence result holds verbatim for global
energy-dissipative weak solutions $(X_{\epsilon}, u_{\epsilon})$ of the $\epsilon$-regularized system
(eliminating requirement~(i)) provided they remain free of self-contact on $[0,T_{0}]$.
\end{remark}

\begin{lemma}[Uniform Short-Time Admissibility and Non-Foldback]\label{lem:short-time-admissibility}
Let $\Omega \subset \mathbb{R}^{2}$ be a bounded, simply connected $C^{\infty}$ domain, and let
$X^{(0)} \in \mathcal{A}_{S}$ satisfy the strict interior clearance
$\operatorname{dist}(X^{(0)}(\mathbb{S}^{1}), \partial\Omega) \ge \delta_{0} > 0$ and the
chord-arc condition $|X^{(0)}(s) - X^{(0)}(s')| \ge c_{*}\,d_{\mathbb{S}^{1}}(s,s')$ for all
$s, s' \in \mathbb{S}^{1}$. Suppose the initial energy satisfies the sub-foldback condition
\begin{equation}\label{eq:sub-foldback}
\max_{1 \le j \le k} \sqrt{2c_{j}\,\mathcal{E}_{0}[X^{(0)}]} < \pi.
\end{equation}
Let $\{X_{\epsilon}^{(0)}\}_{\epsilon>0} \subset H_{\mathrm{per}}^{2}(\mathbb{S}^{1})^{2} \cap \mathcal{A}$
be well-prepared initial data satisfying~\eqref{eq:well-prepared}, and suppose
$(X_{\epsilon}, u_{\epsilon})$ is any family of arc-length-preserving
($|\partial_{s}X_{\epsilon}| \equiv 1$) energy-dissipative weak solutions on $[0,T_{0}]$ obeying
\begin{equation}\label{eq:ed-ineq-reg}
\mathcal{E}_{\epsilon}[X_{\epsilon}(t)]
+ \int_{0}^{t} 2\mu\|e(u_{\epsilon}(\tau))\|_{L^{2}(\Omega)}^{2}\,d\tau
\le \mathcal{E}_{\epsilon}[X_{\epsilon}^{(0)}]
\qquad \text{for a.e.\ } t \in [0,T_{0}].
\end{equation}
Then there exist $T_{1} \in (0,T_{0}]$, $\epsilon_{0} > 0$, and $c_{*}' \in (0,c_{*})$---all
independent of $\epsilon$---such that for every $\epsilon \in (0,\epsilon_{0})$ and a.e.\
$t \in [0,T_{1}]$,
\[
X_{\epsilon}(t) \in \mathcal{G}(\delta_{0}/2, 1, c_{*}').
\]
\end{lemma}

\begin{proof}
Set $E_{0} := \mathcal{E}_{0}[X^{(0)}]$. By~\eqref{eq:well-prepared} and~\eqref{eq:sub-foldback},
choose $\eta > 0$, $\epsilon_{0} > 0$, and $\beta_{0} \in (0,\pi/2)$ such that for all
$\epsilon \in (0,\epsilon_{0})$,
\[
\mathcal{E}_{\epsilon}[X_{\epsilon}^{(0)}] \le E_{0} + \eta,
\qquad
\max_{1 \le j \le k} \sqrt{2c_{j}(E_{0} + \eta)} \le \pi - 2\beta_{0}.
\]
Because $|\partial_{s}X_{\epsilon}| \equiv 1$, the upper chord-arc bound
$|X_{\epsilon}(t,s) - X_{\epsilon}(t,s')| \le d_{\mathbb{S}^{1}}(s,s')$ holds automatically.

\medskip
\noindent\emph{Step 1: Uniform equicontinuity and boundary clearance.}
By~\eqref{eq:ed-ineq-reg}, $\|u_{\epsilon}\|_{L^{2}(0,T_{0};V)} \le C$ uniformly in $\epsilon$.
Applying the curvature-independent trace estimate (Lemma~\ref{lem:single-layer}) yields
$\|\dot{X}_{\epsilon}\|_{L^{2}(0,T_{0};H^{1/2}(\mathbb{S}^{1})^{2})} \le C$, so for any
$0 \le t_{1} < t_{2} \le T_{0}$,
\[
\|X_{\epsilon}(t_{2}) - X_{\epsilon}(t_{1})\|_{L^{2}(\mathbb{S}^{1})}
\le \int_{t_{1}}^{t_{2}} \|\dot{X}_{\epsilon}(\tau)\|_{L^{2}(\mathbb{S}^{1})}\,d\tau
\le C(t_{2} - t_{1})^{1/2}.
\]
Since $|\partial_{s}X_{\epsilon}(t,\cdot)| \equiv 1$ gives
$\|X_{\epsilon}(t_{2}) - X_{\epsilon}(t_{1})\|_{W^{1,\infty}(\mathbb{S}^{1})} \le 2$, the
one-dimensional Gagliardo--Nirenberg inequality
$\|g\|_{L^{\infty}(\mathbb{S}^{1})} \le C\|g\|_{L^{2}(\mathbb{S}^{1})}^{1/2}\|g\|_{W^{1,\infty}(\mathbb{S}^{1})}^{1/2}$
implies
\begin{equation}\label{eq:unif-c0-holder}
\|X_{\epsilon}(t) - X_{\epsilon}^{(0)}\|_{C^{0}(\mathbb{S}^{1})} \le C_{1}t^{1/4}
\qquad \forall\, t \in [0,T_{0}].
\end{equation}
By~\eqref{eq:well-prepared}, shrinking $\epsilon_{0}$ if necessary ensures
$\|X_{\epsilon}^{(0)} - X^{(0)}\|_{C^{0}(\mathbb{S}^{1})} \le \delta_{0}/4$. Choosing
$T_{1} \in (0,T_{0}]$ so that $C_{1}T_{1}^{1/4} \le \delta_{0}/4$ yields
\[
\operatorname{dist}(X_{\epsilon}(t,\mathbb{S}^{1}), \partial\Omega)
\ge \delta_{0} - \frac{\delta_{0}}{4} - \frac{\delta_{0}}{4} = \frac{\delta_{0}}{2}
\qquad \forall\, t \in [0,T_{1}].
\]

\medskip
\noindent\emph{Step 2: Local chord-arc bound near each crease $s_{j} \in S$.}
Fix $r > 0$ small enough that the neighborhoods $I_{j}(r) := (s_{j}-r, s_{j}+r)$ are
pairwise disjoint and satisfy
\[
\max_{1 \le j \le k} \sqrt{2\!\left(c_{j} + \frac{2r}{b_{0}}\right)(E_{0} + \eta)}
\le \pi - \beta_{0}.
\]
Shrinking $\epsilon_{0}$ if necessary, \eqref{eq:compliance} guarantees
$\int_{I_{j}(r)} b_{\epsilon}(\tau)^{-1}\,d\tau \le c_{j} + \frac{2r}{b_{0}}$ for all
$\epsilon \in (0,\epsilon_{0})$. For any $s, s' \in I_{j}(r)$ with $s < s'$ and a.e.\
$t \in [0,T_{0}]$, the Cauchy--Schwarz inequality and~\eqref{eq:ed-ineq-reg} give
\[
|\theta_{\epsilon}(t,s') - \theta_{\epsilon}(t,s)|
= \left|\int_{s}^{s'} \kappa_{\epsilon}(t,\tau)\,d\tau\right|
\le \left(\int_{I_{j}(r)} b_{\epsilon}(\tau)|\kappa_{\epsilon}(t,\tau)|^{2}\,d\tau\right)^{1/2}
    \left(\int_{I_{j}(r)} b_{\epsilon}(\tau)^{-1}\,d\tau\right)^{1/2}
\le \pi - \beta_{0}.
\]
Set $\theta_{\max} := \sup_{\tau \in [s,s']} \theta_{\epsilon}(t,\tau)$,
$\theta_{\min} := \inf_{\tau \in [s,s']} \theta_{\epsilon}(t,\tau)$, and let
$\bar{\theta} := \frac{1}{2}(\theta_{\max} + \theta_{\min})$. Because
$\theta_{\max} - \theta_{\min} \le \pi - \beta_{0}$, we have
$|\theta_{\epsilon}(t,\tau) - \bar{\theta}| \le \frac{\pi - \beta_{0}}{2}$ for all
$\tau \in [s,s']$. Projecting $X_{\epsilon}(t,s') - X_{\epsilon}(t,s)$ onto the unit bisector
$e_{\mathrm{mid}} := (\cos\bar{\theta}, \sin\bar{\theta})$ and using
$|\partial_{s}X_{\epsilon}| \equiv 1$ yields
\begin{equation}\label{eq:local-ca-crease}
|X_{\epsilon}(t,s') - X_{\epsilon}(t,s)|
\ge \int_{s}^{s'} \cos\bigl(\theta_{\epsilon}(t,\tau) - \bar{\theta}\bigr)\,d\tau
\ge \sin\!\left(\frac{\beta_{0}}{2}\right)|s' - s|.
\end{equation}

\medskip
\noindent\emph{Step 3: Local chord-arc bound away from $S$.}
On the compact outer set $K_{r} := \mathbb{S}^{1} \setminus \bigcup_{j=1}^{k} I_{j}(r/2)$,
\eqref{eq:compliance} implies $b_{\epsilon}(s) \ge b_{0}/2$ for all $\epsilon \in (0,\epsilon_{0})$
sufficiently small. Hence~\eqref{eq:ed-ineq-reg} yields
\[
\int_{K_{r}} |\kappa_{\epsilon}(t,\tau)|^{2}\,d\tau
\le \frac{4}{b_{0}}(E_{0} + \eta) =: M_{r}^{2}.
\]
For any $s, s' \in K_{r}$ with $d_{\mathbb{S}^{1}}(s,s') \le r_{1} := \min\bigl(\frac{r}{4}, \frac{\pi^{2}}{16M_{r}^{2}}\bigr)$,
Cauchy--Schwarz gives $|\theta_{\epsilon}(t,s') - \theta_{\epsilon}(t,s)| \le M_{r}d_{\mathbb{S}^{1}}(s,s')^{1/2} \le \frac{\pi}{4}$.
Projecting onto the unit tangent $\tau_{\epsilon}(t,s)$ yields
\begin{equation}\label{eq:local-ca-outer}
|X_{\epsilon}(t,s') - X_{\epsilon}(t,s)|
\ge \cos\!\left(\frac{\pi}{4}\right)d_{\mathbb{S}^{1}}(s,s')
= \frac{\sqrt{2}}{2}\,d_{\mathbb{S}^{1}}(s,s').
\end{equation}

\medskip
\noindent\emph{Step 4: Global chord-arc bound.}
Set $r_{0} := \min(r/4, r_{1}) > 0$. Any pair $s, s' \in \mathbb{S}^{1}$ with
$d_{\mathbb{S}^{1}}(s,s') < r_{0}$ lies entirely inside either some $I_{j}(r)$ (covered
by~\eqref{eq:local-ca-crease}) or $K_{r}$ (covered by~\eqref{eq:local-ca-outer}). For all
remaining pairs with $d_{\mathbb{S}^{1}}(s,s') \ge r_{0}$, shrinking $\epsilon_{0}$ and
$T_{1}$ so that $\|X_{\epsilon}^{(0)} - X^{(0)}\|_{C^{0}(\mathbb{S}^{1})} \le \frac{c_{*}r_{0}}{8}$
and $C_{1}T_{1}^{1/4} \le \frac{c_{*}r_{0}}{8}$ in~\eqref{eq:unif-c0-holder} gives
\[
|X_{\epsilon}(t,s) - X_{\epsilon}(t,s')|
\ge |X^{(0)}(s) - X^{(0)}(s')| - 2\!\left(\frac{c_{*}r_{0}}{8} + \frac{c_{*}r_{0}}{8}\right)
\ge \frac{c_{*}}{2}\,d_{\mathbb{S}^{1}}(s,s').
\]
Setting $c_{*}' := \min\bigl(\frac{c_{*}}{2}, \sin(\beta_{0}/2), \frac{\sqrt{2}}{2}\bigr) > 0$
completes the proof.
\end{proof}

\begin{corollary}[Unconditional Short-Time Convergence for Weak Solutions]\label{cor:uncond-short-time}
Under the hypotheses of Theorem~\ref{thm:eps-limit} together with the sub-foldback
condition~\eqref{eq:sub-foldback}, any family of arc-length-preserving energy-dissipative weak
solutions $(X_{\epsilon}, u_{\epsilon})$ of the $\epsilon$-regularized Stokes--Peskin system
satisfying~\eqref{eq:ed-ineq-reg} converges unconditionally on the uniform short time interval
$[0,T_{1}]$ from Lemma~\ref{lem:short-time-admissibility}:
\[
X_{\epsilon} \longrightarrow X \quad \text{strongly in } C([0,T_{1}]; C^{0}(\mathbb{S}^{1})^{2}),
\qquad
u_{\epsilon} \longrightarrow u \quad \text{strongly in } L^{2}(0,T_{1}; V),
\]
as $\epsilon \to 0^{+}$.
\end{corollary}

\begin{proof}
This follows immediately by combining Lemma~\ref{lem:short-time-admissibility} with
Theorem~\ref{thm:eps-limit} (and Remark~\ref{rem:unif-admissibility}) on $[0,T_{1}]$.
\end{proof}

\appendix
\section{Explicit 2D Hinge Lubrication and Rayleigh-Quotient Conditioning}\label{app:lubrication}

Consider two rigid panels of length $L/2$ joined at the origin with interior angle $\theta \in (0,\pi)$, parameterized by $X_{1}(s_{1}) = s_{1}(\cos(\theta/2), \sin(\theta/2))$ and $X_{2}(s_{2}) = s_{2}(\cos(\theta/2), -\sin(\theta/2))$ for $s_{1}, s_{2} \in [0,L/2]$. For the 2D Oseen tensor $J_{ij}^{2D}(x,y) = \frac{1}{4\pi\mu}[-\delta_{ij}\ln|x-y| + \frac{(x_{i}-y_{i})(x_{j}-y_{j})}{|x-y|^{2}}]$, set
\[
G_{11,22} := \int_{0}^{L/2}\int_{0}^{L/2} J_{22}^{2D}(X_{1}(s_{1}), X_{1}(s_{2}))\,ds_{1}\,ds_{2},
\qquad
G_{12,22}(\theta) := \int_{0}^{L/2}\int_{0}^{L/2} J_{22}^{2D}(X_{1}(s_{1}), X_{2}(s_{2}))\,ds_{1}\,ds_{2}.
\]

\begin{proposition}[Squeezing-Mode Cancellation Asymptotics]\label{prop:squeezing}
As $\theta \to 0^{+}$, both $G_{11,22}$ and $G_{12,22}(\theta)$ remain finite, and $0 < G_{11,22} - G_{12,22}(\theta) \le C(\mu)L^{2}\sin(\theta/2)$.
\end{proposition}

\begin{proof}
Setting $u = 2s_{1}/L$, $v = 2s_{2}/L$, and $a = \sin(\theta/2)$, direct calculation gives
\[
G_{11,22} - G_{12,22}(\theta) = \frac{L^{2}}{32\pi\mu}\int_{0}^{1}\int_{0}^{1}\left[\ln\!\left(1 + \frac{4a^{2}uv}{(u-v)^{2}}\right) - \frac{8a^{2}(1-a^{2})uv}{(u-v)^{2} + 4a^{2}uv}\right]du\,dv.
\]
Substituting $w = (u-v)/(2a\sqrt{uv})$ cancels the leading $\mathcal{O}(a)$ constant because $\int_{-\infty}^{\infty}\ln(1+w^{-2})\,dw = \int_{-\infty}^{\infty}\frac{2}{1+w^{2}}\,dw = 2\pi$, leaving $G_{11,22} - G_{12,22}(\theta) \le C(\mu)L^{2}a$.
\end{proof}

\begin{proposition}[Rayleigh-Quotient Ill-Conditioning Bound]\label{prop:conditioning}
Let $\Omega \subset \mathbb{R}^{2}$ be a bounded smooth domain containing a closed 4-panel articulated envelope with fold-angle vector $q = (\theta_{1}, \theta_{2}, \theta_{3}, \theta_{4})^{T}$, uniform clearance $\operatorname{dist}(\Sigma, \partial\Omega) \ge \delta_{0} > 0$, and discrete Dirichlet--Stokes mobility matrix $G_{4}(q)$ constructed from $G_{\Omega} = J^{2D} + R_{\Omega}$ restricted to $(\operatorname{span}\{n\})^{\perp}$. As any interior angle $\theta_{k} \to 0^{+}$, $\kappa(G_{4}(q)) \ge c/\sin(\theta_{k}/2)$ for $c = c(\Omega, \delta_{0}, L, \mu) > 0$.
\end{proposition}

\begin{proof}
Testing the Rayleigh quotient with the antisymmetric squeezing mode $v_{\mathrm{sq}}$ placing $\pm\frac{1}{\sqrt{2}}e_{2}$ on the two panels meeting at hinge $k$ gives $\lambda_{\min}(G_{4}(q)) \le C(\Omega, \delta_{0}, \mu)L^{2}\sin(\theta_{k}/2)$ by Proposition~\ref{prop:squeezing} and smoothness of $R_{\Omega}$. Testing on a fixed mean-zero tangential shearing mode $v_{\mathrm{sh}}$ gives $\lambda_{\max}(G_{4}(q)) \ge c_{1}(\Omega, \delta_{0}, \mu)L^{2} > 0$. Dividing yields $\kappa(G_{4}(q)) \ge c/\sin(\theta_{k}/2)$.
\end{proof}

\section*{Acknowledgments}
The author conceived the mathematical model, theoretical framework, and proof strategies presented in this work. Google Gemini was utilized as an auxiliary tool for LaTeX typesetting, manuscript structuring, and linguistic refinement. All mathematical proofs, derivations, and calculations were independently verified and finalized by the author, who assumes full responsibility for the mathematical correctness and integrity of this paper.

\end{document}